\documentclass[letterpaper]{article}
\usepackage{xurl}
\usepackage[hyperfootnotes=false]{hyperref}

\usepackage[preprint]{icml2027}
\usepackage{amsmath,amssymb,amsthm,mathtools}
\usepackage[only,llbracket,rrbracket]{stmaryrd}
\usepackage{fontspec}
\usepackage{placeins}
\usepackage{stfloats}
\usepackage{graphicx,booktabs}
\usepackage{tikz}
\usepackage{flushend}

\newcommand{\riftRepo}{https://github.com/NJUWallSpider/RIFT}
\makeatletter
\newcommand{\printTitleThanks}{%
  \begingroup
  \renewcommand{\thefootnote}{\fnsymbol{footnote}}%
  \@thanks
  \setcounter{footnote}{0}%
  \endgroup
}
\makeatother

\icmltitlerunning{Mixed-Integer Programming with Verifiable LLM-Driven Solve-Time Algorithm Design}
\hypersetup{pdfsubject={Preprint}}

\begin{document}
\twocolumn[
  \renewcommand{\thefootnote}{\fnsymbol{footnote}}
  \icmltitle{Mixed-Integer Programming with\texorpdfstring{\\}{ }%
    Verifiable LLM-Driven Solve-Time Algorithm Design%
    \texorpdfstring{\thanks{This research was supported by National Key Research and Development Program of China [2025YFA1016902].}}{}}
  \begin{icmlauthorlist}
    \icmlauthor{Haozhen Bai}{nju}
    \icmlauthor{Qian Hu}{nju}
    \icmlauthor{Caihua Chen}{nju}
  \end{icmlauthorlist}
  \icmlaffiliation{nju}{School of Management and Engineering, Nanjing University, Nanjing, China}
  \icmlcorrespondingauthor{Haozhen Bai}{\href{mailto:baihaozhen@smail.nju.edu.cn}{baihaozhen@smail.nju.edu.cn}}
  \icmlcorrespondingauthor{Qian Hu}{\href{mailto:huqian@nju.edu.cn}{huqian@nju.edu.cn}}
  \icmlcorrespondingauthor{Caihua Chen}{\href{mailto:chchen@nju.edu.cn}{chchen@nju.edu.cn}}
  \vskip 0.3in
]
\printTitleThanks
\printAffiliationsAndNotice{\raggedright}

% Allow short columns to break naturally instead of stretching paragraph gaps.
\raggedbottom
\setlength{\parskip}{3pt plus 0.5pt minus 0.8pt}
\setlength{\intextsep}{7pt plus 1pt minus 2pt}
\setlength{\floatsep}{8pt plus 1pt minus 2pt}
\setlength{\dblfloatsep}{8pt plus 1pt minus 2pt}
\setlength{\textfloatsep}{10pt plus 1pt minus 2pt}
\setlength{\dbltextfloatsep}{10pt plus 1pt minus 2pt}

\begingroup
\exhyphenpenalty=10000
\begin{abstract}
Large language models (LLMs)
can design algorithms tailored to individual mixed-integer programs.
Even when these algorithms find optimal solutions,
the LLM's arguments for optimality may be flawed.
We introduce RIFT, a system for verifiable solve-time algorithm
design that pairs a conventional solver with an LLM agent.
The agent combines results from custom algorithms and external
solvers into proofs in Lean. RIFT independently checks each proof
against the original problem before using it to justify termination.
With one hour per instance, including remote LLM inference and
verification, RIFT solved 236 of the 240 MIPLIB 2017 benchmark instances.
The agent's proofs were decisive in 111 cases, including eight of
the nine instances Gurobi left unsolved.
Under the same local resource limits and with the same relative
gap tolerance of 0.01\%, Gurobi solved 231 and a portfolio of
HiGHS and CP-SAT solved 172.
\end{abstract}

\endgroup
\section{Introduction}
\label{sec:introduction}

Large language models (LLMs) have opened up new possibilities for automatic algorithm design.
FunSearch~\citep{romeraparedes2024funsearch} and EoH~\citep{liu2024eoh}, for example, use feedback from program execution to develop heuristics that can be applied across many instances of an optimization problem.
The cost of designing a heuristic can therefore be spread over many subsequent applications.
In mixed-integer programming (MIP), recent studies have shown that LLMs can also inspect an individual instance, identify its mathematical structure, and devise algorithms tailored to it~\citep{gu2026automip,huang2026llm4mip,optinagi2026agenticmipsolvers}.
We call this approach \emph{solve-time algorithm design}.
Here, algorithm design counts against the time available to solve that instance.

A candidate solution can be checked directly against the original constraints.
A global lower bound, however, must hold for every feasible solution of a minimization problem.
Establishing such a bound may require a mathematical argument specific to both the instance and the algorithm.
In their study of LLM-assisted MIP solving, \citet{huang2026llm4mip}
report that most claims of improved dual bounds still
require human verification.

Consider the MIPLIB instance \texttt{neos-848589} (Appendix~\ref{app:f-reformulation}).
An LLM agent recognized a facility location problem in the anonymized MIP.
It replaced each customer’s shipment variables with a single variable representing that customer’s total transportation cost and derived constraints on these costs.
HiGHS solved the smaller model in 1.6~seconds.
But why should a lower bound for this 1,483-variable model also hold for the original problem with 550,539 variables?
The system must verify this automatically within the time limit, without knowing the agent’s algorithm in advance.

We propose \emph{verifiable solve-time algorithm design}.
The key idea is to let the solving system determine what must be proved
to justify termination, while leaving the agent free to decide how to prove it.
In the facility location example, the agent proved that every
feasible shipping plan in the original problem maps to a feasible
solution of the smaller model with the same cost.
The HiGHS lower bound therefore applied to the original problem.
Our system, RIFT, independently checked the proof and confirmed that HiGHS had processed the model used in it.
The entire process, including algorithm design, execution, and verification, took less than four minutes.

To our knowledge, RIFT is the first MIP solving system to combine open-ended
algorithm design by an LLM agent with independent verification of
the agent’s global claims during the solve.

We make three contributions.

\begin{itemize}
  \item \textbf{Verifiable solve-time algorithm design.} We develop a framework for combining mathematical reasoning with results from custom algorithms and external solvers in proofs about the original optimization problem. The framework specifies how to verify these proofs and makes the underlying trust assumptions explicit.
  \item \textbf{Unified executable formalization.} We introduce a modeling approach in Lean~\citep{demoura2021lean4} that supports mathematical reasoning, exact comparison with the original problem, and calls to external solvers through shared model definitions. We implement this approach in RIFT, which runs an autonomous LLM agent alongside a conventional MIP solver. Our implementation is available on \href{\riftRepo}{GitHub}.
  \item \textbf{End-to-end evaluation.} On MIPLIB 2017 Benchmark~v2, RIFT solved 236 of 240 instances within one hour per instance, five more than Gurobi. RIFT and Gurobi-8 each ran on eight physical cores, and RIFT's time budget included remote LLM inference and verification. RIFT solved eight of the nine instances that Gurobi left unsolved. In all eight cases, independently verified proofs generated by the agent justified termination.
\end{itemize}

\begin{figure*}[!t]
  \centering
  \includegraphics[width=\textwidth]{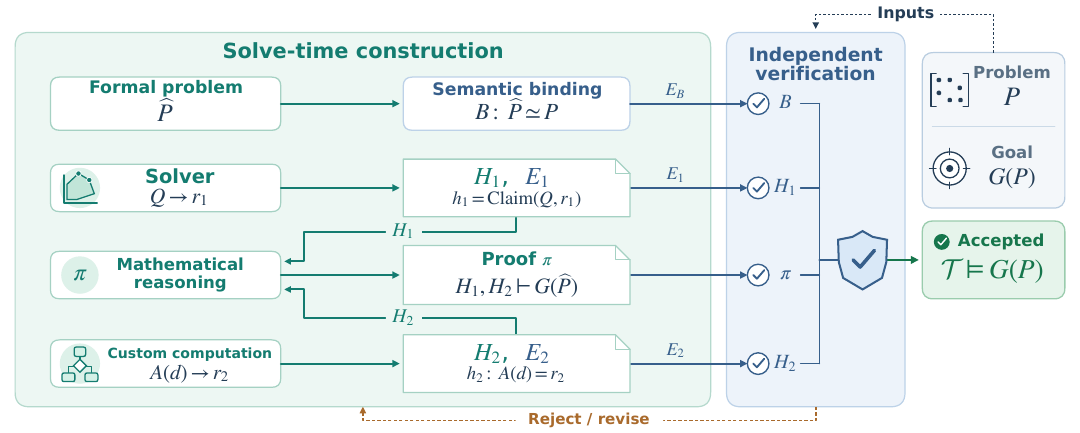}
  \captionsetup{labelfont=small,textfont=it,justification=centering,width=0.58\textwidth,skip=10pt}
  \caption{Compositional verification through semantic binding, mathematical reasoning, and computation.}
  \label{fig:vstad-proof-flow}
\end{figure*}

\FloatBarrier
\section{Verifiable Solve-Time Algorithm Design}
\label{sec:verifiable_stad}

Figure~\ref{fig:vstad-proof-flow} illustrates our framework for compositional
verification in solve-time algorithm design.
We first identify which claims require proof. We then explain how
to check that the formalized problem is equivalent to the original
problem, that the evidence supports the computational premises,
and that the conclusion follows from those premises.

\subsection{Mathematical Claims and Proof Obligations}
\label{sec:proof-obligations}

We represent an optimization problem as \(P=(D,F,f)\), where \(D\) is the decision space, \(F(x)\) indicates whether decision \(x\) satisfies all constraints, and \(f\colon D\rightarrow\mathbb R\) is the objective function.
We call \(F\) the feasibility predicate and consider minimization problems throughout.

The system can check a candidate solution directly against the constraints of the original problem. Table~\ref{tab:optimization-claims} lists global optimization claims that typically require further mathematical proof.
Let \(G(P)\) denote the mathematical claim that the system must prove about \(P\).

\begin{table}[!hb]
  \centering
  \captionsetup{labelfont=small}
  \caption{Global mathematical claims for optimization problems.}
  \label{tab:optimization-claims}
  \small
  \setlength{\tabcolsep}{2pt}
  \thickmuskip=3mu
  \renewcommand{\arraystretch}{1.30}
  \begin{tabular*}{\columnwidth}{@{\extracolsep{\fill}}ll@{}}
    \toprule
    Claim & Mathematical definition \\
    \midrule
    Global lower bound & \(\forall x\in D,\ F(x)\Rightarrow f(x)\ge L\) \\
    Infeasibility & \(\forall x\in D,\ \neg F(x)\) \\
    Unboundedness & \(\forall b\in\mathbb{R},\ \exists x\in D:\ F(x)\land f(x)<b\) \\
    Optimality    & \(F(x^\star)\land\forall x\in D\colon (F(x)\Rightarrow f(x^\star)\le f(x))\) \\
    \bottomrule
  \end{tabular*}
\end{table}

\subsection{Semantic Binding}
\label{sec:semantic-binding}

Let \(P\) be the original problem and \(\widehat P\) the formalized problem used in the proof.
To apply a proof about \(\widehat P\) to \(P\), we establish the equivalence of the two problems. We call this process semantic binding.

Let \(P=(D_P,F_P,f_P)\) and \(Q=(D_Q,F_Q,f_Q)\) be optimization problems.
If there is a bijection \(\sigma\colon D_P\rightarrow D_Q\) such that for all \(x \in D_P\),
\[
\begin{aligned}
F_P(x)&\iff F_Q(\sigma(x)),\\
F_P(x)&\Rightarrow f_P(x)=f_Q(\sigma(x)),
\end{aligned}
\]
then the problems are semantically equivalent under \(\sigma\), written \(P\simeq Q\).

Semantically equivalent problems have the same set of feasible objective values.
Thus, a global lower bound or a claim of infeasibility or unboundedness for either problem also holds for the other. Optimal solutions can be mapped in both directions.
We denote the binding claim by \(B:\widehat P\simeq P\) and write \(G(\widehat P)\) for the claim corresponding to \(G(P)\) under this mapping.

\subsection{Mathematical Reasoning and Computation}
\label{sec:reasoning-computation}

The system can construct auxiliary optimization problems or specialized algorithms for \(\widehat P\).
A computational premise is a mathematical proposition established by computation and used in a proof. The certificates or records supporting it constitute computational evidence.

\paragraph{Mathematical reasoning.}
From premises \(\Phi_1,\ldots,\Phi_m\), mathematical reasoning derives the desired conclusion \(\Psi\).
These premises may come from model definitions, existing theorems, or computational results.
In MIP solving, the system can derive valid inequalities, prove relationships between models, or establish properties of algorithms. For example, it can prove that a search covers all possible solutions.

\paragraph{Solver-based computation.}
Let \(Q\) be an auxiliary optimization problem and \(r_1\) the result returned by a solver.
The solver premise \(h_1=\operatorname{Claim}(Q,r_1)\) expresses the claim about \(Q\) supported by \(r_1\), such as a global lower bound on \(Q\).
The corresponding evidence \(e_1\) may be a solver certificate or a solver record accepted under explicit trust assumptions.
If \(Q\) is proved to be a relaxation of \(\widehat P\), any global lower bound on \(Q\) is also a global lower bound on \(\widehat P\).

\paragraph{Custom computation.}
Let \(A\) be a deterministic algorithm with well-defined inputs and outputs, \(d\) its input, and \(r_2\) the result of the computation.
The computational fact \(h_2:A(d)=r_2\) can serve as a premise for subsequent mathematical reasoning.
The system can establish this premise by formal computation or by checking a computational certificate. It can also accept the program's output under explicit trust assumptions.

\subsection{Compositional Verification}
\label{sec:compositional-verification}

Let \(H_1\) and \(H_2\) denote the sets of computational premises from solvers and custom algorithms, respectively, and let \(E_1\) and \(E_2\) denote the corresponding computational evidence.
The system constructs a proof \(\pi:H_1,H_2\vdash G(\widehat P)\). Independent verification comprises three checks.

\begin{itemize}
  \item Semantic binding. Check that the evidence \(E_B\) establishes semantic equivalence between the formalized and original problems, \(B:\widehat P\simeq P\).
  \item Validity of computation. Confirm that the evidence \(E_1,E_2\) supports the premises \(H_1,H_2\) and that the solver calls and custom computations used the models, algorithms, and inputs specified in the proof.
  \item Correctness of reasoning. Check that the proof \(\pi\) derives \(G(\widehat P)\) from \(H_1,H_2\).
\end{itemize}

Let \(\mathcal T\) denote the mathematical axioms and computational trust assumptions on which independent verification relies.
If all three checks pass, then \(\mathcal T\models B\) and \(\mathcal T\models h\) for every premise \(h\in H_1\cup H_2\). The proof \(\pi\) then yields \(\mathcal T\models G(\widehat P)\).
Semantic binding \(B\) transfers this claim to the original problem, giving
\[
\mathcal T\models G(P).
\]

\begin{figure*}[!t]
  \centering
  \includegraphics[width=\textwidth]{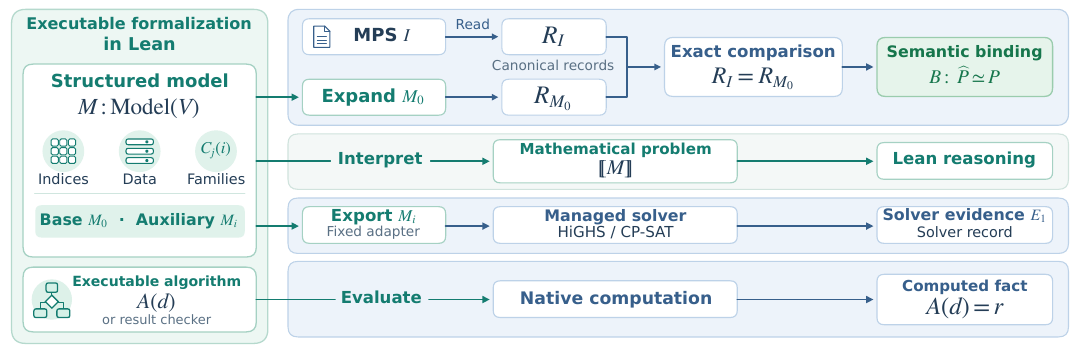}
  \captionsetup{labelfont=small}
  \caption[Unified Executable Formalization]{Unified Executable Formalization.
    A single structured model in Lean supports mathematical proofs, linear expansion into exact model data for comparison with the original MPS file, and calls to external solvers through a fixed interface.
    Results from executable algorithms and solvers can serve as premises in mathematical proofs.}
  \label{fig:unified-formalization}
\end{figure*}

\section{RIFT}
\label{sec:rift}

\begin{figure*}[t]
  \centering
  \includegraphics[width=0.96\textwidth]{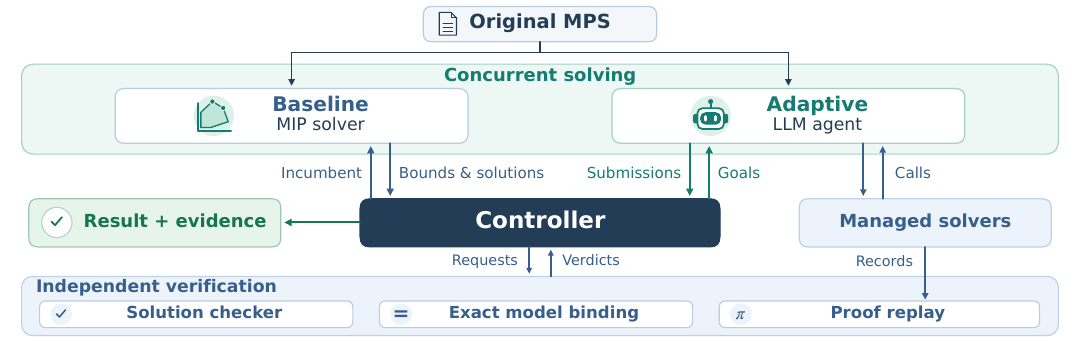}
  \captionsetup{labelfont=small}
  \caption[System Architecture of RIFT]{System Architecture of RIFT.
    Baseline and Adaptive run in parallel. The Controller tracks progress, issues proof goals, and decides when to terminate.
    The independent verifier checks candidate solutions, model bindings, and mathematical proofs. The managed interface records calls to external solvers and returns solver receipts.}
  \label{fig:system-architecture}
\end{figure*}

Applying the framework in Section~\ref{sec:verifiable_stad} to MIP solving raises two questions. How can we check that an LLM agent's formal model faithfully represents the problem in the original MPS file? How can we ensure that an external solver actually processes the auxiliary model used in the proof?

Mathematical proofs often exploit a problem's combinatorial structure, whereas solvers need explicit variables, constraints, and coefficients. An agent that constructs these representations separately must also prove that they correspond.

RIFT addresses both questions with a unified executable formalization (UEF) in Lean. The agent uses one model definition to construct proofs, generate linear model data, and call external solvers.

\subsection{Unified Executable Formalization}
\label{sec:unified-formalization}

\paragraph{Structured executable models.}
A structured model \(M\) comprises a finite variable index set \(V\), a domain for each variable, an affine objective function, and constraint families (Figure~\ref{fig:unified-formalization}). Lean represents the variable index set as a finite type.
Each family is defined by a finite index set \(I_j\) and a constraint-generation function \(C_j\), where \(C_j(i)\) is the constraint at index \(i\).
For a variable assignment \(x\colon V\to\mathbb R\), the feasibility predicate is
\[
  F_M(x)=(\forall v\in V,\ x(v)\in D_v)
  \land(\forall j,\ \forall i\in I_j,\ C_j(i)(x)),
\]
where \(D_v\) is the domain of variable \(v\).
Together, the feasibility predicate and the objective function define the mathematical semantics \(\llbracket M\rrbracket\) of the model.

In a facility location problem, the agent can use customer and facility index sets \(I\) and \(J\) to define shipment variables \(x_{ij}\) and express customer demand as the constraint family
\[
  \sum_{j\in J}x_{ij}=d_i,\qquad i\in I.
\]
A proof can use this structure directly, for example by summing the demand constraints over all customers. Enumerating the indices yields explicit linear constraints and coefficients from the same definition.

% Keep the statement with its display while allowing a break after it.
For every structured model, RIFT proves in Lean that
\[
  \operatorname{expandMIP}(M)=\operatorname{ok}(L)
  \Longrightarrow \llbracket M\rrbracket\simeq\llbracket L\rrbracket,
\]
where \(L\) is the linear model returned on success. Feasible solutions before and after expansion correspond one to one, and corresponding solutions have equal objective values (Appendix~\ref{app:c-expansion}).
% The correspondence applies whenever the expansion succeeds.

\paragraph{Exact model binding.}
Given an MPS file, the agent constructs a Lean model of the original problem, called the base model \(M_0\).
RIFT independently expands \(M_0\) into a linear model \(L\) and reads the original MPS file with a rational number parser.
It compares the variable domains, objective function, and constraints exactly, entry by entry.
If the records match and the parser, exporter, and comparison procedure are correct, the linear expansion theorem gives
\[
  \widehat P=\llbracket M_0\rrbracket \simeq\llbracket L\rrbracket\simeq P.
\]
RIFT computes a model identity from the base model and all its definitional
dependencies to check that later proofs use the model verified against the
original MPS file.

\paragraph{Solver-based computation.}
A proof may rely on a lower bound for an auxiliary model \(Q\).
Lean checks the deduction from this premise.
RIFT must also verify that the solver processed \(Q\).
With UEF, the Lean definition of \(Q\) used in the premise also generates the solver input.
A fixed adapter supports linear and mixed-integer programs and integer models with combinatorial constraints such as table constraints.
We call solvers invoked this way (HiGHS and CP-SAT) \emph{managed solvers}.

A \emph{solver receipt} records the model identity, actual input, and result of each call.
RIFT checks that the receipt matches the model in the proof and supports the claimed bound or status.
For linear programs (LPs), RIFT can recompute a lower bound from dual multipliers using exact rational arithmetic.
Other solver premises rely on correct model conversion and solver execution.

\paragraph{Custom computation.}
The agent can explore specialized algorithms in any language and define the corresponding executable algorithm or result checker in Lean.
Running these definitions can establish computational facts of the form \(A(d)=r\) or verify candidate results from external programs. Proofs can combine these facts with properties of the algorithm or the correctness of the checker to derive further claims.

\subsection[Independent Verification and Computational Reuse]{Independent Verification and Computational~Reuse}
\label{sec:independent-verification}

RIFT verifies mathematical proofs and their dependencies independently. It avoids repeating computations by reusing results under explicit trust assumptions.

For each instance, RIFT starts a separate, persistent Lean verifier process and preloads the necessary trusted libraries.
The verifier reads the compiled Lean modules submitted by the agent and uses the Lean kernel to recheck proof terms and their logical dependencies. We call this process proof replay.
Replay need not repeat every computation the proof depends on. Verification runs in the background while the agent continues solving.

After checking the proof goal and model identity, RIFT reuses a previously verified exact model binding.
Lean records successful native checks as computational axioms.
During replay, RIFT traces proof dependencies and checks each computational axiom against the permitted forms. Reuse assumes that the compiler, runtime, and native implementations preserve the semantics of the Lean definitions.
RIFT verifies managed solver premises against solver receipts.

RIFT's correctness guarantees depend on the components and execution environment that make up its trusted computing base (TCB).
These include the Lean kernel, the fixed modeling library and toolchain, and the programs that parse, export, and compare models.
RIFT also assumes that no unauthorized changes are made to the independent verification environment, models, proofs, or solver records during verification.
Reusing results from native computation and external solvers entails additional trust assumptions about those computations. Appendix~\ref{app:c-trust} lists the guarantees and trust assumptions at each stage.

\subsection{System Architecture}
\label{sec:system-architecture}

RIFT runs two processes in parallel (Figure~\ref{fig:system-architecture}).
Baseline runs a conventional general-purpose MIP solver. In Adaptive, a single
LLM agent designs algorithms, runs them, and constructs mathematical proofs.
It draws on the structure of the instance, Baseline's progress, and feedback
from earlier computations.
The Controller coordinates both processes, manages proof goals, and decides when to
terminate.

An independent solution checker tests candidates from both processes against the original problem using the specified feasibility and integrality tolerances.
The Controller maintains the best accepted solution as the incumbent. Its objective value is the primal bound \(U\), an upper bound for minimization.
To guide subsequent search, the Controller can inject improved feasible solutions from Adaptive into the running HiGHS solver in Baseline.

The Controller records global optimization claims from Adaptive as provisional. When a provisional global lower bound and the incumbent's objective value meet the target gap, the Controller issues a proof goal.

\begingroup\displaywidowpenalty=10000
For a relative optimality gap tolerance \(\epsilon\), the agent must prove that every feasible solution \(x\) of the original problem satisfies
\[
  f(x)\ge U-\epsilon|U|.
\]
If Adaptive reports infeasibility or unboundedness, the Controller issues the corresponding proof goal.
\par\endgroup

Baseline continues solving while Adaptive constructs a proof and awaits verification. RIFT trusts the Baseline solver and can terminate on the basis of its global bounds or findings of infeasibility or unboundedness.
The Controller accepts an Adaptive claim only if it passes independent verification and still matches the current proof goal and binding version.
Once either process meets the termination criteria, the Controller ends the solve and records whether Baseline or an accepted Adaptive proof supplied the decisive claim.

\FloatBarrier
% Table style shared by the main text and experimental appendices.
\newcommand{\ExpTableStyle}{%
  \centering
  \captionsetup{labelfont=small}%
  \small
  \renewcommand{\arraystretch}{1.18}%
  \setlength{\tabcolsep}{3pt}}

% Queue the two-column table early to place Table 2 near its first reference in Section 4.2.
\begin{table*}[!t]
  \ExpTableStyle
  \caption{End-to-end performance on all 240 MIPLIB 2017 Benchmark v2 instances. Rejected counts runs with invalid success reports.}
  \label{tab:main-performance}
  \begin{tabular*}{\linewidth}{@{\extracolsep{\fill}}lcccccc@{}}
    \toprule
    Method & Solved $\uparrow$ & Feasible $\uparrow$ & Rejected $\downarrow$ & SGM-1 (s) $\downarrow$ & PAR-2 (s) $\downarrow$ & PDI (s) $\downarrow$ \\
    \midrule
    RIFT & 236 & 233 & 0 & 144.23 & 435.20 & 118.94 \\
    Gurobi-8 & 231 & 231 & 0 & 43.12 & 488.62 & 146.91 \\
    HiGHS-8 & 169 & 224 & $1^{\dagger}$ & 296.82 & 2,458.31 & 583.06 \\
    HiGHS-4 & 162 & 225 & 0 & 344.37 & 2,657.73 & 606.05 \\
    HiGHS-4 $\parallel$ CP-SAT-4 & 172 & 227 & 0 & 232.12 & 2,331.76 & 491.77 \\
    \bottomrule
  \end{tabular*}
  \par\smallskip
  \begin{minipage}{\linewidth}\footnotesize
  $^{\dagger}$ On \texttt{app1-2}, HiGHS-8 reported an optimal value of $-37$, inconsistent with the value of $-41$ given by the \href{https://miplib.zib.de/instance_details_app1-2.html}{MIPLIB website} and other solvers. We classified this as a solver error.
  \end{minipage}
\end{table*}

\section{Experiments}
\label{sec:experiments}

\subsection{Experimental Setup}
\label{sec:exp-setup}

\paragraph{Benchmark and baselines.}
We evaluated five configurations on the 240 instances of MIPLIB 2017 Benchmark~v2~\citep{gleixner2021miplib}. We anonymized instance, row, and column names and randomly permuted the rows and columns. All five used the same files. Each run was independent, with no reuse of solver records or generated methods across instances.

We compared RIFT with Gurobi-8, HiGHS-8, HiGHS-4, and a simulated parallel portfolio of HiGHS-4 and CP-SAT-4. The suffixes indicate the number of physical cores. For the 74 instances compatible with CP-SAT, the portfolio returned the first valid result from independent runs of the two solvers. It used HiGHS-4 alone on the remaining 166.

\paragraph{Resources and timing.}
On an AMD EPYC 9755, RIFT allocated two physical cores to HiGHS and six to Adaptive. Adaptive used \texttt{gpt-6.3-astra} with \texttt{high} reasoning effort. The one-hour wall-clock limit covered the entire run, including remote LLM inference, algorithm design and execution, proof construction, and independent verification.

\paragraph{Evaluation.}
We counted an instance as solved if the run reached a relative optimality gap of \(10^{-4}\) or established infeasibility or unboundedness within the time limit. We used each conventional solver's termination status and excluded reports found to be incorrect in a post-run audit. RIFT followed the acceptance rules in Section~\ref{sec:system-architecture}.

We assigned unsolved instances 3,600~seconds for the shifted geometric mean of solving times (SGM-1, one-second shift) and 7,200~seconds for penalized average runtime (PAR-2). The primal--dual integral (PDI) measures the area under the normalized gap curve, rewarding earlier progress. Bounds from Adaptive enter the PDI only after acceptance. Appendices~\ref{app:agent}, \ref{app:repro}, and~\ref{app:d-resources} detail the protocol and resource usage.

\subsection{End-to-End Solving Performance}
\label{sec:exp-performance}

RIFT solved 236 of the 240 instances, reaching the target gap on 229 and establishing infeasibility on 7 (Table~\ref{tab:main-performance}). Compared with the open-source portfolio, RIFT found feasible solutions on six more instances (233 vs. 227) but met the termination criteria on 64 more (236 vs. 172). On all four instances where RIFT timed out, Adaptive found a feasible solution that passed verification, but the gap never narrowed enough to trigger a proof goal (Appendix~\ref{app:f-failures}).

\begin{figure}[!htb]
  \centering
  \captionsetup{labelfont=small}
  \includegraphics[width=\columnwidth]{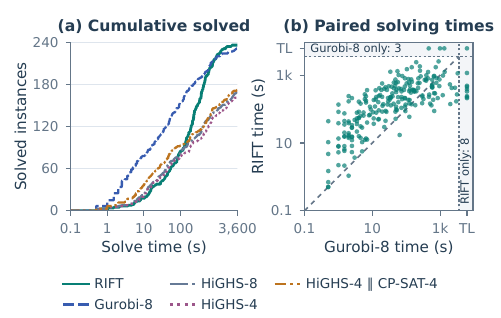}
  \caption{End-to-end solving performance. (a) Cumulative number of solved instances. (b) Paired solving times for RIFT and Gurobi-8. The time-limit margins (TL) indicate unsolved instances.}
  \label{fig:main-performance}
\end{figure}

The comparison with Gurobi-8 depended on the time budget (Figure~\ref{fig:main-performance}a). In the first minute, Gurobi-8 solved 138 instances and RIFT solved 64. By 30 minutes, RIFT had solved 233 instances and Gurobi-8 had solved 224. At one hour, the counts were 236 and 231, respectively. RIFT solved eight of the nine instances Gurobi-8 left unsolved, each with an independently verified proof from Adaptive. Gurobi-8 solved three of the four that RIFT left unsolved.

Gurobi-8 was faster on 190 of the 228 instances both solved (Figure~\ref{fig:main-performance}b) and had a lower SGM-1 overall. Under PAR-2, the penalties for Gurobi-8's five additional timeouts outweighed its speed advantage, giving RIFT a 10.9\% lower score.

The ranking by mean PDI likewise depended on a small
set of instances (Table~\ref{tab:d-complementarity}).
On the 228 jointly solved instances, Gurobi-8 had a
lower mean PDI than RIFT (65.42 vs. 99.09~seconds).
On the eight instances solved only by RIFT, mean PDI was 252.27~seconds
for RIFT and 2,082.44~seconds for Gurobi-8.
RIFT's gains on
these eight instances more than offset its deficit on the
other 232, giving it a 19.0\% lower mean PDI overall.

\subsection{Verification Effectiveness and Efficiency}
\label{sec:exp-verification}

\paragraph{Role of computation.}
Baseline supplied the decisive claim on 125 of the 236 instances RIFT solved. On the other 111, RIFT terminated on the basis of a proof from Adaptive (Table~\ref{tab:main-sources}). Of these proofs, 108 used native computation, managed solver results, or both. In 69 of the 78 proofs that used managed solvers, the agent employed reformulation, decomposition, or a combination of methods (Appendix~\ref{app:d-methods}). A recurring task was therefore to show how a result for an auxiliary model implied a bound on the original problem.

\begin{table}[!htb]
  \ExpTableStyle
  \caption{Termination sources and proof dependencies among the 236 solved instances.}
  \label{tab:main-sources}
  \begin{tabular*}{\linewidth}{@{\extracolsep{\fill}}lcccc@{}}
    \toprule
    \shortstack[l]{Termination\\source} & \shortstack{Native\\computation} & \shortstack{Managed\\solver premises} & Count & Ratio \\
    \midrule
    Baseline & N/A & N/A & 125 & 52.97\% \\
    Adaptive & & & 111 & 47.03\% \\
    \hspace{0.8em}Formal proof & No & No & 3 & 1.27\% \\
    \hspace{0.8em}Formal proof & Yes & No & 30 & 12.71\% \\
    \hspace{0.8em}Formal proof & No & Yes & 43 & 18.22\% \\
    \hspace{0.8em}Formal proof & Yes & Yes & 35 & 14.83\% \\
    \midrule
    Total & & & 236 & 100\% \\
    \bottomrule
  \end{tabular*}
\end{table}

\paragraph{Validation checks.}
Of the 167 instances on which RIFT initiated exact model binding, 3 showed data mismatches.
All three models passed after correction.
Across 120 paired tests on 29 instances, each original passed and each modification failed the intended check (Appendix~\ref{app:e-validation}).
In 20 pairs, we held the receipt fixed and substituted another instance's model in the proof.
In 20 others, we required a lower bound one unit above what the receipt supported.

\paragraph{Time to an accepted proof.}
RIFT solved all 131 instances on which the Controller issued a proof goal (Appendix~\ref{app:d-proof}). Baseline finished first on 20. For the remaining 111, the median time from the first goal to proof acceptance was 114.32~seconds. Constructing the proof accounted for most of this interval, with a median of 113.80~seconds compared with 0.32~seconds for replay. Model binding can precede the first goal and took a median of 2.86~seconds.

% Queue the two tables for Section 4.4 early in the two-column layout.
\begin{table}[!t]
  \ExpTableStyle
  \caption{Fixed Matrix Base retains UEF for managed solver calls. Proof-supported stops require an accepted Adaptive proof.}
  \label{tab:main-design}
  \setlength{\tabcolsep}{1pt}
  \begin{tabular*}{\linewidth}{@{\extracolsep{\fill}}lcccc@{}}
    \toprule
    Method & Solved $\uparrow$ & \shortstack{Proof-supported\\stops} & \shortstack{SGM-1\\(s) $\downarrow$} & \shortstack{PAR-2\\(s) $\downarrow$} \\
    \midrule
    Solver Orchestration & 44 & 14 & 311.52 & 2,285.42 \\
    Adaptive-only & 60 & 60 & 281.67 & 430.61 \\
    No Solution Injection & 59 & 28 & 164.09 & 515.51 \\
    Fixed Matrix Base & 60 & 28 & 151.05 & 351.74 \\
    RIFT & 60 & 28 & 144.98 & 326.22 \\
    \bottomrule
  \end{tabular*}
\end{table}

\begin{table*}[!b]
  \ExpTableStyle
  \caption{Effect of mandatory proofs on 240 instances. SGM-1 uses reported stopping times before the post-run audit.}
  \label{tab:main-cost}
  \begin{tabular*}{\linewidth}{@{\extracolsep{\fill}}lccccc@{}}
    \toprule
    Method & SGM-1 (s) $\downarrow$ & Reported stops & Baseline & Adaptive & Verified proofs \\
    \midrule
    RIFT w/o Mandatory Proofs & 89.33 & 238 & 100 & 138 & 0 \\
    RIFT & 144.23 & 236 & 125 & 111 & 111 \\
    \bottomrule
  \end{tabular*}
\end{table*}

\paragraph{Computational reuse.}
To isolate the effect of reuse, we rechecked 30 accepted proofs with individual reuse mechanisms disabled (Appendix~\ref{app:e-reuse}). Reusing binding records gave a median speedup of \(20.49\times\) over full rebinding. For the 24 proofs involving managed solvers, reusing solver records gave a median speedup of \(41.44\times\) over rerunning the solvers.

\subsection{Design Evaluation}
\label{sec:exp-design}

We evaluated all five designs on the same 60 instances,
using the same LLM and identical local resource limits (Table~\ref{tab:main-design}).
We sampled 15 from each of four HiGHS-8 difficulty strata (Appendix~\ref{app:repro-subset}).

\paragraph{Autonomous algorithm design.}
Since 78 of the 111 accepted proofs used managed solvers, we tested whether solver selection, configuration, and scheduling alone could match RIFT's performance. Solver Orchestration restricted Adaptive to these operations on the original model and retained the proof requirement. It solved 44 of 60 instances, compared with all 60 for RIFT. The hardest stratum accounted for 13 of the 16 timeouts. In all 16, the time limit expired before the Controller issued a proof goal. On 14 of these 16 instances, full RIFT terminated with an accepted Adaptive proof (Appendix~\ref{app:e-strata}).

\paragraph{Parallel solving.}
Adaptive-only used all eight cores and also solved all 60 instances. Running Baseline in parallel reduced SGM-1 from 281.67 to 144.98~seconds. The largest gain came in the easiest stratum, where Baseline supplied every decisive claim and SGM-1 fell from 131.17 to 20.66~seconds. In the hardest stratum, Adaptive proofs justified termination on 14 of 15 instances (Table~\ref{tab:e-strata}). In a separate comparison, disabling solution injection into Baseline raised SGM-1 from 143.46 to 155.69~seconds on the 59 instances both configurations solved.

\paragraph{Base model representation.}
We compared RIFT with Fixed Matrix Base, which translates the MPS file directly into a sparse matrix in Lean, bypassing semantic binding.
The agent must reason about this matrix without RIFT’s modeling or proof tools for the base model.
Both designs retain UEF’s executable solver interface for auxiliary models.
In this variant, 13 of 28 accepted proofs used managed solver premises.
Both designs solved all 60 instances.
RIFT constructed proofs faster on 19 of the 27 instances solved by proof in both runs.
Median construction times were 112.63~seconds for RIFT and 180.77 for Fixed Matrix Base.
Fixed Matrix Base received its first proof goal earlier than RIFT on 19 of the 27 instances (Table~\ref{tab:e-proof-construction}).
Across all 60, RIFT's SGM-1 was 4.0\% lower.

\paragraph{Mandatory proofs.}
The short replay times in Section~\ref{sec:exp-verification} exclude the work of constructing a proof. To measure the end-to-end cost of requiring one, we allowed Adaptive's claims to trigger termination immediately while retaining candidate solution checks. Across all 240 instances, SGM-1 fell from 144.23 to 89.33~seconds, and reported successes rose from 236 to 238 (Table~\ref{tab:main-cost}). Differences in search paths may also contribute to this timing gap.

An audit of the 138 unverified Adaptive reports found one lower bound that exceeded the MIPLIB optimum by more than the allowed tolerance (Appendix~\ref{app:e-audit}). The other 137 reports passed this numerical check.

A separate run of full RIFT illustrates what such a check can miss. On \texttt{square47}, the agent proposed a lower bound of 16. During proof construction, it discovered that its pruning rule counted two regions separately even though a single square could cover both. After correcting the rule and repeating the search, the agent proved the same bound of 16 (Appendix~\ref{app:f-failures}).

\subsection{A Specialized Search for \texttt{markshare2}}
\label{sec:exp-case}

In the facility location example in Section~\ref{sec:introduction}, the agent used an external solver to bound a reformulated problem. On \texttt{markshare2}, the agent designed its own search to prove that a feasible solution of value 1 was optimal. Since the objective takes nonnegative integer values, it sufficed to rule out a solution of value 0.

The agent combined seven equations into a single congruence modulo \(2^{62}\) that any such solution would have to satisfy. It split the 60 binary variables into four groups and used a meet-in-the-middle search to find subset sums satisfying the congruence. Native computation found no match. The agent proved in Lean that the search covered every binary assignment, establishing a global lower bound of 1 without relying on an external solver result.

RIFT solved the instance in 332.21~seconds. By then, Baseline had explored about 1.94 million branch-and-bound nodes and its lower bound was still 0. Appendix~\ref{app:cases} gives the derivations for this instance and seven others.

\FloatBarrier
\section{Related Work}
\label{sec:related_work}

\paragraph{Algorithm Design.}
FunSearch, EoH, and \mbox{AlphaEvolve} use feedback from execution to select and improve candidate programs~\citep{romeraparedes2024funsearch,liu2024eoh,novikov2025alphaevolve}.
Agentic \mbox{MIP Research} automatically generates and evaluates constraint propagation plugins for SCIP~\citep{xu2026agenticmip}.

\paragraph{Instance-Specific MIP Solving.}
GRIMIP and APEC tailor solver configurations to each instance~(\citealp{luo2026grimip}, \citeyear{luo2026apec}).
AutoMIP and \mbox{OptinAGI} allow open-ended design, in which the agent can devise and combine methods across algorithm families (Table~\ref{tab:rift-design-verification}).
AutoMIP checks feasibility and objective values without requiring optimality proofs~\citep{gu2026automip}.
\mbox{OptinAGI} reports checks of most derivations against the input and agreement with MIPLIB reference values~\citep{optinagi2026agenticmipsolvers}.

\paragraph{Formal Models and Execution.}
FLARE verifies MILP reformulations in Lean~\citep{robbins2026flare}.
RPX certifies MILP reformulations using exact arithmetic \citep{bai2026rpx}.
LeanCSP verifies both reformulations and \mbox{solver certificates} without trusting the solver \citep{manrique2026leancsp}.

\paragraph{Certifying Optimization.}
VIPR uses fixed inference rules for MIP proofs.
LeanVIPR provides a formally verified checker in Lean for VIPR certificates~\citep{cheung2017vipr,song2026leanvipr}.
RIFT combines theorems, results from custom algorithms, and managed solver claims in one proof.
An agent's global claim can justify termination only after RIFT independently checks the proof against the original MIP within the solving budget.

\begin{table}[!t]
  \ExpTableStyle
  \caption{Algorithm design and verification in MIP solving.}
  \label{tab:rift-design-verification}
  \setlength{\tabcolsep}{2pt}
  \renewcommand{\arraystretch}{1.0}
  \begin{tabular*}{\columnwidth}{@{\extracolsep{\fill}}lll@{}}
    \toprule
    \textbf{System} & \textbf{Design scope} & \textbf{Verification policy} \\
    \midrule
    NSCG & Cut generation & Lean verifies cuts \\
    \multicolumn{2}{@{}l}{\citep{sun2026nscg}} & and separators. \\
    \addlinespace[2pt]
    AgenticGlobalizer & Reformulation & Lean checks rules. \\
    \multicolumn{2}{@{}l}{\citep{dekker2026agenticglobalizer}} & An agent checks code. \\
    \addlinespace[2pt]
    LLM4MIP & Open-ended & Most dual bound claims \\
    \multicolumn{2}{@{}l}{\citep{huang2026llm4mip}} & require human review. \\
    \addlinespace[2pt]
    OptinAGI & Open-ended & Checks vary by instance. \\
    \multicolumn{2}{@{}l}{\citep{optinagi2026agenticmipsolvers}} & No mandatory proof check. \\
    \addlinespace[2pt]
    \textbf{RIFT} & Open-ended & Agent-derived global \\
    & & claims require checked \\
    & & proofs to justify stopping. \\
    \bottomrule
  \end{tabular*}
\end{table}

\section{Conclusion \& Limitations}
\label{sec:conclusion}

RIFT demonstrates that a MIP solving system can delegate algorithm design to an LLM agent while retaining control over which global claims justify termination.
The system specifies what must be proved without prescribing how the agent should establish it.
On 111 MIPLIB instances, independently checked proofs from the agent justified termination within the one-hour solving budget.

RIFT does not require trust in the agent’s mathematical reasoning.
Its guarantees rely on the trusted components in Table~\ref{tab:c-trust},
including the Baseline solver and, when used, native computation and managed
solvers.
RIFT does not yet independently check certificates for all
claims made by external solvers.

The benefits of autonomous algorithm design depend on instance structure, the capabilities of the language model, and the computational budget.
We anonymized the instances and randomly permuted their rows and columns.
If the LLM memorized any benchmark instances during training, this could still have affected its performance.
Future work includes reducing the trusted computing base, accelerating proof construction, and evaluating RIFT on a broader set of new instances.

\section*{Code and Data Availability}

The RIFT source code, experimental data, and scripts for anonymizing the instances and reproducing the results are available from the \href{\riftRepo}{GitHub repository}.
The scripts regenerate the tables and figures from the archived run records.

\section*{Impact Statement}

This work aims to advance the use of machine learning in
mathematical optimization. By enabling verifiable algorithm
design at solve time, it may make specialized optimization
methods more accessible across a range of applications.
The broader societal impacts depend on the applications
and the objectives being optimized.

\section*{AI Disclosure Statement}

We used generative AI tools to assist with software
development, experimental design, interpretation of results,
and manuscript preparation. RIFT itself uses an LLM agent
to design algorithms and construct proofs, which are
independently verified as described in Section~\ref{sec:rift}.
The authors reviewed the AI-assisted materials and take
full responsibility for the content of this paper.

\FloatBarrier
\bibliographystyle{icml2027}
% Allow a little flexibility for long author lists and URLs in narrow columns.
\AddToHookNext{cmd/thebibliography/after}{\setlength{\rightskip}{0pt plus 3pt}}
\setlength{\bibsep}{6pt plus 2pt minus 2pt}
\bibliography{refs}

\flushcolsend
\onecolumn
\appendix
\counterwithin{table}{section}
\counterwithin{figure}{section}
\raggedbottom
% Keep spacing consistent around paragraphs, equations, and floats in the single-column appendices.
\setlength{\parskip}{3pt plus 1pt minus 1pt}
\setlength{\intextsep}{7pt plus 2pt minus 2pt}
\setlength{\textfloatsep}{10pt plus 2pt minus 2pt}
\setlength{\floatsep}{8pt plus 2pt minus 2pt}
\setlength{\abovedisplayskip}{6pt plus 1pt minus 3pt}
\setlength{\belowdisplayskip}{\abovedisplayskip}
\setlength{\belowdisplayshortskip}{3pt plus 1pt minus 2pt}
\captionsetup{skip=6pt}

\section{Agent Configuration and Prompts}
\label{app:agent}

This appendix describes how the agent interacts with RIFT and lists the language model, tools, and runtime settings used in our experiments.
Appendix~\ref{app:repro} covers the hardware, solver configurations, run records, and evaluation protocol.
Table~\ref{tab:a-agent-config} lists the runtime settings for the main experiment.

\subsection{Agent Initialization and Runtime Configuration}
\label{app:agent-config}

RIFT starts a separate Codex session for each instance and uses the persistent goal feature (Goal) to keep the agent working on the same task across interaction turns.
At initialization, RIFT provides the anonymized original MPS file, model metadata, Baseline logs, instructions for querying the Controller's status, the Lean modeling interface, and a list of authorized tools.
The agent can alternate between solving, model binding, and proof construction.

The Controller continuously processes candidate solutions, claims, and verification events. Each instance has a time budget, with no limit on cumulative token usage or the number of interaction turns.

When the agent marks the task as \texttt{blocked} because it temporarily cannot proceed, the Controller waits for the current turn and any pending verification to finish.
On the first occurrence, the system allows one retry if the solve has yet to terminate and time remains.
Subsequently, the Controller attempts to resume the task only after further progress in solving or verification.
For example, Baseline may return its first valid bound, or a global or primal bound may improve by at least the specified threshold. Other triggers include a model binding result, a new proof goal, rejection of a proof, and acceptance or retraction of an earlier claim.
In our experiments, the threshold for an improvement was \(10^{-4}\max\{1,|b|\}\), where \(b\) was the corresponding valid bound when the task paused.

To resume, RIFT sets the original goal back to \texttt{active} in the same Codex session, retaining the existing workspace, models, and solver receipts. The agent uses the time remaining in the current solve.
If the attempt fails, the Controller waits for further progress in solving or verification before trying again.

An optional Observer reports progress from a separate read-only session and takes no part in solving decisions or proof acceptance.
Adaptive disables session memory, multi-agent capabilities, external MCP interfaces, and automatic inclusion of project guidance files in the prompt.

\begin{table}[!htb]
  \ExpTableStyle
  \caption{Adaptive configuration for the MIPLIB 2017 runs.}
  \label{tab:a-agent-config}
  \begin{tabular*}{\linewidth}{@{\extracolsep{\fill}}p{0.53\linewidth}p{0.43\linewidth}@{}}
    \toprule
    Setting & Value \\
    \midrule
    RIFT revision in the batch protocol & \href{\riftRepo/tree/v0.5.0}{v0.5.0} \\
    Codex version & 0.180.0 \\
    Inference model & \texttt{gpt-6.3-astra} \\
    Reasoning effort & \texttt{high} \\
    Per-instance token and turn limits & None \\
    Allowed backends & HiGHS, CP-SAT, PySAT (including CaDiCaL), Z3 \\
    Network policy & Off \\
    Observer enabled & No \\
    Lean & 4.36.0 \\
    CPython & 3.13.18 \\
    uv & 0.13.12 \\
    C/C++ compilers on the EPYC host &
      \shortstack[l]{GCC/G++ 13.3.0\\Clang/Clang++ 18.1.3} \\
    \bottomrule
  \end{tabular*}
\end{table}

Z3 served only as an exploratory tool and supplied no proof premises. The agent used CaDiCaL via PySAT for exploration and via Lean's built-in \texttt{bv\_decide} tactic in one of the 111 accepted proofs (Appendix~\ref{app:c-computation}).

The reproducibility package includes copies of the dependency files from the main experiment. The project configuration pins the Lean version and its dependencies, including a \href{https://github.com/leanprover-community/mathlib4/commit/fc4f59e577feb1a4956671bc04ac18aaaf8cd842}{specific revision of Mathlib}.

\subsection{Adaptive Prompts and Proof Guidance}
\label{app:agent-prompts}

Table~\ref{tab:a-prompts} lists the four types of prompt templates used by RIFT.
Adaptive's task is to solve the original problem as quickly as possible within the time budget and to construct proofs for the goals issued by the Controller.
The agent can choose which tools to use and in what order, construct auxiliary models, or write specialized algorithms.

\begin{table}[!htb]
  \ExpTableStyle
  \caption{Adaptive prompt templates used in the main experiment.}
  \label{tab:a-prompts}
  \begin{tabular*}{\linewidth}{@{\extracolsep{\fill}}lp{0.69\linewidth}@{}}
    \toprule
    Template & Purpose \\
    \midrule
    Main task & Solving and proof tasks, available interfaces, and acceptance criteria \\
    Persistent goal & The persistent goal and conditions for task completion \\
    Context & Instance data, tools, computing environment, and permissions \\
    Feedback & Controller status, goal updates, and verification feedback \\
    \bottomrule
  \end{tabular*}
\end{table}

\FloatBarrier
The package also includes the prompt templates and a record of which template each instance used. One version of the main task template was used for 237 instances and a second for the other 3. The versions differed only in one instruction on invoking the shell under Linux.
The agent could consult general guidelines on modeling and proof construction. The system provided no algorithms or proofs specific to the test instances.

Proof requirements. The agent must import the latest goal module, prove the target theorem for the base model that passed exact model binding, and inspect the axiom dependencies with \mbox{\texttt{\#print axioms}} before submission. The proof and its dependencies may not use \texttt{sorry}, \texttt{admit}, \texttt{sorryAx}, or user-defined axioms.

\subsection{Agent--Controller Interfaces}
\label{app:agent-interfaces}

The agent uses RIFT's command-line interface to report candidate solutions and global optimization claims, check the status of solving, model binding, and proof verification, and submit models and proofs.
All reports retain the optimization sense, coefficient scale, and offset of the original objective function.
Candidate solutions use the MIPLIB SOL format. The verifier recomputes their objective values. All file and directory paths in Table~\ref{tab:a-agent-interfaces} are relative to the workspace for the current solving session.

\begin{table}[!htb]
  \ExpTableStyle
  \caption{Adaptive interaction commands in RIFT. The Controller accepts a proof only after independent verification.}
  \label{tab:a-agent-interfaces}
  \begin{tabular*}{\linewidth}{@{\extracolsep{\fill}}lp{0.41\linewidth}@{}}
    \toprule
    Interface & Purpose \\
    \midrule
    \texttt{rift status -{}-json} & Check progress in both processes, valid bounds, the binding version, the proof goal, and verification status. \\
    \texttt{rift report solution SOL\_FILE} & Submit a candidate solution to the original problem for verification. \\
    \texttt{rift report bound -{}-value VALUE} & Report a global bound pending proof verification. \\
    \texttt{rift report infeasible} / \texttt{rift report unbounded} & Report infeasibility or unboundedness of the original problem. \\
    \texttt{rift report retract CLAIM\_ID} & Retract an incorrect claim. \\
    \texttt{rift model bind -{}-module MODULE -{}-decl DECL} & Submit a base model definition with no free variables. \\
    \texttt{rift proof finish PROOF\_DIR} & Save a snapshot of the compiled proof modules and submit it for independent verification. \\
    \bottomrule
  \end{tabular*}
\end{table}

The Controller initially records the agent's global bounds and claims of infeasibility or unboundedness as provisional claims. It issues, updates, or revokes proof goals as the solve progresses.
Model binding, algorithm exploration, and proof construction can proceed in parallel. Each submission of a base model for verification receives a new binding version number.
The agent can query the latest active proof goal and verified binding version and submit a proof accordingly. Appendices~\ref{app:c-binding} and~\ref{app:c-replay} describe the rules for model identity and proof verification.

\subsection{Execution Permissions and Isolation}
\label{app:agent-permissions}

Adaptive writes and runs programs in a separate session and workspace for each instance. The protocol prohibits sharing solver records or generated methods across instances.
A Linux sandbox restricts file access. The original input, preinstalled tools, Lean modeling library, and shared, fixed Python environment are read-only. Linux cgroup v2 enforces separate CPU core assignments and quotas for the two processes.
In the main experiment, the sandbox blocked internet access for the agent's tools, and the Codex configuration disabled web search. The language model service retained connectivity for remote inference.

The runtime context lists authorized solvers and the thread budget. It instructs the agent to avoid installing additional packages during the run, manage only processes it starts, and share its thread budget among concurrent solvers. The managed solver interface checks the allowlist and allocates available threads.

Appendix~\ref{app:c-trust} gives the trust assumptions for formal verification.

\FloatBarrier
\section{Experimental Reproducibility}
\label{app:repro}

The links below identify the RIFT source revisions. The reproducibility package contains the experimental data, configurations, and scripts.

\subsection{Computational Environment and Solver Configurations}
\label{app:repro-environment}

We ran the experiments on Ubuntu 24.04.5 LTS with an AMD EPYC 9755 processor (128 physical cores) and 192\,GiB of physical memory. For RIFT, Gurobi-8, and HiGHS-8, we pinned each run to 8 physical cores and ran up to 16 instances concurrently. For HiGHS-4 and CP-SAT-4, the corresponding limits were 4 physical cores per run and 32 concurrent instances. RIFT had no per-instance memory limit. Remote LLM inference counted toward end-to-end solving time.

When available memory fell below a preset threshold, the scheduler suspended new launches until available memory recovered.

Gurobi-8 used Gurobi 14.0.0. HiGHS 1.16.1 read MPS files directly. For bounded pure integer models, OR-Tools CP-SAT 9.15.6755 used row-wise coefficient scaling. Of the benchmark instances, 151 contained continuous variables, 11 had unbounded integer domains, and 4 had scaled objective coefficients or objective values outside the range that CP-SAT could represent exactly. The remaining 74 instances could be converted.

For each variant, check out the linked revision and use the configuration listed in Table~\ref{tab:repro-versions}.

\begin{table}[!htb]
  \ExpTableStyle
  \fontsize{9}{9.5}\selectfont
  \renewcommand{\arraystretch}{1.06}
  \caption{Source revisions and configurations for RIFT and its variants.}
  \label{tab:repro-versions}
  \begin{tabular*}{\linewidth}{@{\extracolsep{\fill}}lll@{}}
    \toprule
    Method & Source revision & Configuration \\
    \midrule
    RIFT & \href{\riftRepo/tree/v0.5.0}{v0.5.0} & Main experimental configuration \\
    RIFT w/o Mandatory Proofs & \href{\riftRepo/tree/v0.5.0}{v0.5.0} & Candidate checks retained, no proof required for Adaptive claims \\
    No Solution Injection & \href{\riftRepo/tree/v0.5.0}{v0.5.0} & No solution injection into Baseline \\
    Adaptive-only & \href{\riftRepo/commit/c392a4d7e67412e66c62d45da76a4b7ba454d0e2}{\texttt{c392a4d7}} & Only Adaptive runs \\
    Solver Orchestration & \href{\riftRepo/commit/c61e666fe59d2f74d8df7b6208da0ffcee9a0ea3}{\texttt{c61e666f}} & Adaptive only configures and schedules solvers on the original problem \\
    Fixed Matrix Base & \href{\riftRepo/commit/67045bc30a2af92d54d610dac946ad20c80dae9b}{\texttt{67045bc3}} & Fixed base, UEF for auxiliary models \\
    \bottomrule
  \end{tabular*}
\end{table}

\subsection{Model Anonymization and Row and Column Permutations}
\label{app:repro-input}

\begingroup
\small
\setlength{\parskip}{3pt}
We used a fixed random seed of 42 to assign anonymous identifiers to the 240 instances of MIPLIB 2017 Benchmark v2. For each instance, we initialized an independent pseudorandom number generator with this seed and the original filename, replaced constraint and variable names with anonymous identifiers, and generated random row and column permutations.

We rewrote each MPS file by reordering constraint rows and variable columns according to the permutations and updating the integer variable markers and the references in \texttt{RHS}, \texttt{RANGES}, and \texttt{BOUNDS} accordingly. We preserved the optimization sense, objective coefficients, objective offset, and all original numerical fields.

We restored variable and constraint names using the inverse mapping and compared the original and transformed model data exactly, entry by entry. We checked the dimensions, optimization sense, and objective offset with the MIPLIB Solution Checker. All 240 instances passed. All configurations used the same anonymized inputs. We use the original instance names in this paper. We provide the instance mapping, input validation information, and a script to reconstruct the anonymized inputs from the benchmark instance list.
\par\endgroup

\subsection{Acceptance and Timing Protocol}
\label{app:repro-acceptance}

Termination criteria.
All configurations used a target relative optimality gap of \(10^{-4}\). Conventional solvers reported optimality, infeasibility, or unboundedness according to their own criteria. Solvers may differ in how they define the relative optimality gap and handle zero objective values and numerical anomalies.

We ran HiGHS-4 and CP-SAT-4 independently and aligned their start times afterward to simulate parallel execution. The portfolio took the first valid report of success and combined the bound histories of the two solvers only for computing PDI (Appendix~\ref{app:repro-metrics}).

RIFT computes the gap using the minimization convention throughout. If the global lower bound $L$ exceeds the primal bound $U$, RIFT sets $L$ to $U$ only when $L-U\leq\max\{10^{-7},10^{-14}\max(|U|,|L|)\}$. RIFT cannot terminate on the basis of the gap if either finite bound is missing or a conflict remains unresolved. For bounds satisfying \(L\le U\), the gap is $|U-L|/|U|$ if $U\ne 0$. When $U=0$, the gap is zero if $L=0$ and positive infinity otherwise. RIFT terminates when the bounds meet the target gap or a claim of infeasibility or unboundedness satisfies the rules below.

Solution and claim acceptance.
RIFT uses the MIPLIB 2017 Solution Checker (MIPcc26) to verify candidate solutions independently against the original problem and recompute their objective values. The linear feasibility tolerance is $10^{-6}$ and the integrality tolerance is $10^{-5}$. Global optimization claims from Baseline rely on the correctness of its solver. Those from Adaptive must pass independent verification and be accepted by the Controller. We attribute each solved instance to the process that supplied the global bound or the claim of infeasibility or unboundedness needed for termination. If Adaptive supplied only a feasible solution and Baseline supplied the global bound, we credit Baseline. Termination reports found to be incorrect in the post-run audit count toward Rejected and are excluded from Solved (Table~\ref{tab:main-performance}).

Timing.
The wall-clock budget was $3{,}600$~seconds per instance, including startup, loading, conversion, and shutdown. The external time limit for forcibly stopping processes was $3{,}630$~seconds ($3{,}600$~seconds for the first 16 HiGHS-8 runs). Results obtained after the budget expired did not count toward Solved. We used millisecond timestamps from the session to time the proof stages.

\subsection{Evaluation Metrics}
\label{app:repro-metrics}

Let $N$ be the number of instances, $T$ the time limit, $\mathcal S$ the set of instances solved within the budget, and $t_i$ the time to solve instance $i$.
Set $\tilde t_i=t_i$ for $i\in\mathcal S$ and $\tilde t_i=T$ otherwise.
We use
\[
  \mathrm{SGM\text{-}1}=\exp\!\left(\frac{1}{N}\sum_{i=1}^{N}
  \log(1+\tilde t_i)\right)-1,\qquad
  \mathrm{PAR\text{-}2}=\frac{1}{N}\left(\sum_{i\in\mathcal S} t_i
  + 2T(N-|\mathcal S|)\right).
\]

After converting the bounds for each instance to the minimization convention, we define the normalized gap for valid finite bounds (a primal bound $U$ and a global lower bound $L$) as
\[
g(U,L)=
\begin{cases}
  0, & U=L,\\
  1, & U,L\text{ have opposite signs or }L>U,\\
  \min\!\left\{1,\dfrac{U-L}{\max\{|U|,|L|\}}\right\},
  & \text{otherwise}.
\end{cases}
\]
If either valid finite bound is missing, we set $g=1$.
If the global lower bound slightly exceeds the primal bound but the difference is within the tolerance specified in Appendix~\ref{app:repro-acceptance}, we first set \(L\) to \(U\).
The PDI of each instance is
\[
\mathrm{PDI}_i=\int_0^T g(U_i(t),L_i(t))\,\mathrm dt.
\]
We integrate piecewise, treating the gap as constant between consecutive bound updates. For RIFT, we compute the gap from session events and include global bounds reported by Adaptive only after the Controller accepts them.
For conventional solvers, we estimate PDI from progress logs, CP-SAT callbacks, and termination records. The estimates depend on log precision and sampling frequency.
For the portfolio, at each point up to the first valid report of success or the time limit, we take the smallest primal bound and the largest global lower bound reported so far by either solver.
When a run correctly establishes infeasibility or unboundedness, we set the gap to zero from that point on.
For other runs that terminate early, we carry the last valid gap forward to the time limit.
The overall PDI is the arithmetic mean of the per-instance PDIs.
On \texttt{app1-2}, we exclude from the integral all incorrect lower bounds above $-41$ reported by HiGHS-8.
Proofs or computational results obtained after the time limit do not enter the gap curve for the budgeted interval.

\subsection{Design Evaluation Subset}
\label{app:repro-subset}

We ranked the 240 anonymized instances by difficulty using the HiGHS-8 reports before the post-run audit. We sorted the 170 instances reported optimal or infeasible within $3{,}600$~seconds by increasing recorded solving time, then appended the remaining 70 in random order. We divided the ranking into consecutive strata of 60 and sampled 15 instances without replacement from each stratum. Ranking and sampling used only the HiGHS-8 run records and instance identifiers, with a fixed random seed of \texttt{20261223}. We provide the sampling script and complete instance list.

The post-run audit excluded the incorrect optimality claim for \texttt{app1-2}, bringing the final HiGHS-8 solved count to 169. The strata and sample remained unchanged. All four alternative designs used the same 60 instances in Table~\ref{tab:design-subset}, of which 16 were unsolved by HiGHS-8. The sample contained none of the 4 instances that HiGHS-8 classified as infeasible.

\begin{table}[!ht]
  \ExpTableStyle
  \caption{MIPLIB instances in rank order within each stratum. Time ranges refer to instances with pre-audit success reports from HiGHS-8. Stratum 3 also contains unsolved instances.}
  \label{tab:design-subset}
  \fontsize{8}{8.7}\selectfont
  \setlength{\tabcolsep}{2pt}
  \captionsetup{skip=3pt}
  \renewcommand{\arraystretch}{1.0}
  \begin{tabular*}{\linewidth}{@{\extracolsep{\fill}}lp{0.82\linewidth}@{}}
    \toprule
    \parbox[t]{0.166\linewidth}{Stratum 1 (1--60)\\0.501--39.038 s} & \raggedright \mbox{sp150x300d}, \mbox{drayage-25-23}, \mbox{neos8}, \mbox{mik-250-20-75-4}, \mbox{physiciansched6-2}, \mbox{neos-3046615-murg}, \mbox{markshare\_4\_0}, \mbox{roll3000}, \mbox{rmatr100-p10}, \mbox{neos-1445765}, \mbox{n2seq36q}, \mbox{fiball}, \mbox{piperout-27}, \mbox{swath3}, \mbox{eil33-2}\tabularnewline
    \addlinespace[1.5pt]
    \parbox[t]{0.166\linewidth}{Stratum 2 (61--120)\\41.100--405.636 s} & \raggedright \mbox{snp-02-004-104}, \mbox{qap10}, \mbox{neos-957323}, \mbox{neos-3402294-bobin}, \mbox{cod105}, \mbox{tr12-30}, \mbox{30n20b8}, \mbox{neos-933966}, \mbox{neos-1456979}, \mbox{neos-3216931-puriri}, \mbox{dano3\_5}, \mbox{roi2alpha3n4}, \mbox{gen-ip002}, \mbox{k1mushroom}, \mbox{s250r10}\tabularnewline
    \addlinespace[1.5pt]
    \parbox[t]{0.166\linewidth}{Stratum 3 (121--180)\\419.456--3,434.235 s} & \raggedright \mbox{csched007}, \mbox{reblock115}, \mbox{var-smallemery-m6j6}, \mbox{pg5\_34}, \mbox{glass-sc}, \mbox{graph20-20-1rand}, \mbox{sp97ar}, \mbox{neos-631710}, \mbox{leo1}, \mbox{netdiversion}, \mbox{atlanta-ip}, \mbox{50v-10}, \mbox{academictimetablesmall}, \mbox{rococoB10-011000}, \mbox{radiationm40-10-02}\tabularnewline
    \addlinespace[1.5pt]
    \parbox[t]{0.166\linewidth}{Stratum 4 (181--240)\\None solved} & \raggedright \mbox{neos-3754480-nidda}, \mbox{neos-5093327-huahum}, \mbox{ic97\_potential}, \mbox{sing326}, \mbox{irish-electricity}, \mbox{lectsched-5-obj}, \mbox{fhnw-binpack4-4}, \mbox{gfd-schedulen180f7d50m30k18}, \mbox{proteindesign122trx11p8}, \mbox{neos-4338804-snowy}, \mbox{bab6}, \mbox{neos-3656078-kumeu}, \mbox{neos-4954672-berkel}, \mbox{supportcase42}, \mbox{supportcase6}\tabularnewline
    \bottomrule
  \end{tabular*}
\end{table}
\FloatBarrier

\section{Formalization and Verification Details}
\label{app:formalization}

This appendix gives the semantics of the modeling language introduced in Section~\ref{sec:rift}, the linear expansion theorem, and the rules and trust assumptions for independent verification.

\subsection{Structured Modeling Language and Semantics}
\label{app:c-model}

\paragraph{Finite index spaces.}
The modeling library supports index sets defined by lists or arrays with no duplicate elements, Cartesian products, and tagged disjoint unions. It also supports dependent pairs, in which the range of the second index depends on the first.
For a finite index set \(I\) of size \(n_I\), the encoding \(e_I:I\to\operatorname{Fin}(n_I)\) and decoding \(d_I:\operatorname{Fin}(n_I)\to I\) are inverses, where \(\operatorname{Fin}(n)=\{0,\ldots,n-1\}\).
Thus, for any predicate \(p:I\to\mathrm{Prop}\),
\[
  \bigl(\forall i\in I,\ p(i)\bigr)
  \iff
  \bigl(\forall k\in\operatorname{Fin}(n_I),\ p(d_I(k))\bigr).
\]
Enumerating the integer indices visits every element of the original set exactly once.

\paragraph{Model semantics.}
Variables can take real, integer, or binary values. Their domains can also be unions of several finite integer intervals.
Given a variable assignment \(x:V\to\mathbb R\), an affine expression evaluates to \(a(x)=a_0+\sum_k a_k x(v_k)\), where \(a_0,a_k\in\mathbb Q\).
The modeling language supports both linear constraints and combinatorial constraints such as table constraints, with a unified mathematical semantics for both.
Let \(a_f\) denote the objective expression, with \(s=1\) for minimization and \(s=-1\) for maximization. Using the feasibility predicate \(F_M\) from Section~\ref{sec:unified-formalization}, we define the model semantics as
\[
  \llbracket M\rrbracket=(D_M,F_M,f_M),\qquad
  D_M=(V\to\mathbb R),\qquad f_M(x)=s\,a_f(x).
\]

\subsection{Formal Correctness of Linear Expansion}
\label{app:c-expansion}

\theoremstyle{definition}
\newtheorem{expansiontheorem}{Theorem}[section]
\begin{expansiontheorem}
\label{thm:c-expansion}
If a structured model \(M\) expands successfully into an explicit linear model \(L\) that preserves variable domains, i.e., \(\operatorname{expandMIP}(M)=\operatorname{ok}(L)\), then \(\llbracket M\rrbracket\simeq\llbracket L\rrbracket\).
The assignment map \mbox{\(\sigma_M\colon D_M\to(\operatorname{Fin}(n_V)\to\mathbb R)\)} defined by \(\sigma_M(x)(k)=x(d_V(k))\) is a bijection, and for every \(x\in D_M\),
\[
  F_M(x)\iff F_L(\sigma_M(x)),\qquad
  f_M(x)=f_L(\sigma_M(x)).
\]
\end{expansiontheorem}

\begingroup
\setlength{\parskip}{2pt}
\paragraph{Proof outline.}
The formal proof of Theorem~\ref{thm:c-expansion} proceeds in three steps.
\begin{enumerate}
  \setlength{\itemsep}{1pt}
  \item Reindexing.
  Enumerate the constraints in each family and reindex the variables with consecutive integers from a finite index set. Because encoding and decoding are inverses, each variable index occurs exactly once, and assignments before and after expansion correspond one to one. Reindexing preserves the values of the constraint and objective expressions.
  \item Structural validation.
  Validate the model data format, variable and constraint names, variable domains, and references to variables. This check concerns only whether the model is well formed. It need not determine the feasibility of the underlying problem.
  \item Linear normalization.
  Combine terms involving the same variable, eliminate zero coefficients, move constants in affine expressions to the right-hand side of each constraint, split ranged constraints, and represent binary variables as integer variables with bounds \([0,1]\). The modeling library proves separately that each transformation preserves feasibility and objective values.
\end{enumerate}
\endgroup

The variable correspondence theorem ensures that variable names and corresponding assignments agree before and after expansion, providing the basis for subsequent model binding.

\paragraph{Applicability.}
The expansion theorem applies to every structured model that expands successfully into an explicit linear model, regardless of the instance size or data.
Linear expansion supports linear constraints and binary variables, as well as real and integer variables that are bounded, unbounded on one side, or unbounded on both sides. The expansion function returns an error for unsupported domains or constraint types.
The CP-SAT interface can export more general integer optimization models. Both export procedures use formally verified reindexing. MPS parsing, data serialization, and model conversion for solvers remain part of the trusted computing base.

\subsection{Exact Model Binding and Identity}
\label{app:c-binding}

\paragraph{Exact comparison.}
Let \(I\) be the original MPS file, \(P\) the original problem it represents, and \(M_0\) the base model constructed by the agent.
To canonicalize model records, RIFT sums the coefficients of repeated terms, drops zero coefficients, and uses exact rationals.
An independent rational number parser generates the record \(R_I\) from \(I\). RIFT freezes the source of the base model and its dependencies, recompiles them in isolation, expands \(M_0\) into \(L\), and exports \(R_{M_0}\).
For binding and managed solver calls, the exporter rejects models with local dependencies marked \texttt{unsafe}, \texttt{partial}, \texttt{extern}, or \texttt{implemented\_by}. It recompiles the checked definitions using only trusted compiler extensions.

Both records contain the optimization sense, objective coefficients, and objective offset, as well as variable names and domains. For each constraint, they contain its name, type (\(\le\), \(\ge\), or \(=\)), right-hand side, and nonzero coefficients.
The system matches variables and constraints by name and compares the records exactly, entry by entry, checking for missing, duplicate, or extra variables and constraints.
The comparison is insensitive to row and column order and to how repeated terms and zero coefficients are represented.
Assuming that the parser, exporter, and comparison procedure are correct, Theorem~\ref{thm:c-expansion} gives
\[
  R_I=R_{M_0}
  \Longrightarrow
  \llbracket M_0\rrbracket\simeq\llbracket L\rrbracket\simeq P,
\]
where the assignment map from the base model to the original problem is \(\tau\circ\sigma_{M_0}\) and \(\tau\) is the variable permutation determined by matching column names.

\paragraph{Model identity.}
The model identity covers the kernel-checked base model declaration and all its transitive definitional dependencies.
The verifier recomputes this identity for the model in the proof and checks it against the current binding.
A change to the base model or any of its definitional dependencies requires rebinding.

\subsection{Acceptance of Computational Premises}
\label{app:c-computation}

\paragraph{Custom computation.}
To use a program \(C\) to check a candidate result \(r\), one must prove \(C(d,r)=\mathrm{true}\Longrightarrow\Psi(d,r)\), where \(\Psi(d,r)\) is the computational claim to be established.
The Lean kernel can check some computations directly.
When a native check succeeds, Lean introduces an axiom stating that the corresponding Boolean expression equals \texttt{true}.
RIFT checks each such axiom's name and type against the patterns for \texttt{native\_decide}, \texttt{decide +native}, or \texttt{bv\_decide}.
For \texttt{bv\_decide}, Lean checks CaDiCaL's LRAT certificates by native computation.
During replay, RIFT reuses the result under the assumptions in Section~\ref{sec:independent-verification}. These also cover implementations selected through \texttt{implemented\_by}, \texttt{extern}, or \texttt{csimp}.

\paragraph{Managed solver premises.}
Only managed calls to HiGHS or CP-SAT can supply solver premises of the form
\[
  \operatorname{IsLowerBound}(\llbracket M\rrbracket,L),\qquad
  \operatorname{IsInfeasible}(\llbracket M\rrbracket),\qquad
  \operatorname{IsUnboundedBelow}(\llbracket M\rrbracket).
\]

\begingroup
\setlength{\parskip}{2pt}
For each explicit solver premise, the system checks the following conditions.
\begin{itemize}
  \setlength{\itemsep}{1pt}
  \item The model referenced in the proof, including the definitions on which it depends, matches the model the solver actually processed.
  \item The solver record comes from a managed solver call that RIFT made for the current instance. The record fully documents the input, the model conversion program, and the result.
  \item The global bound or status returned by the solver supports the claim required by the proof.
\end{itemize}
\endgroup

The proof must specify its required global lower bound \(L\) in an exact rational representation that the system can parse. If the solver directly returns a global bound \(b\) with a permitted status, the system checks \(sb\ge L\) under the minimization convention.
For infeasibility and unboundedness premises, the system requires the corresponding explicit solver status. The current implementation supports infeasibility results from HiGHS and CP-SAT and unboundedness results from HiGHS.

When RIFT uses global bounds or statuses returned directly by a MIP solver or CP-SAT, it relies on the correctness of the solver, the model conversion program, and numerical conversions. HiGHS uses floating-point model data. CP-SAT supports floating-point objectives, and the model conversion interface restricts the integer domains and constraint formats it can accept. RIFT converts floating-point bounds returned by the solver to an exact numerical representation for comparison with the bounds required by the proof. This conversion cannot eliminate numerical errors introduced during solving.

\paragraph{Rational LP bounds.}
\begingroup
For a linear program solved by HiGHS, RIFT can use row dual multipliers to compute a valid rational lower bound on the exact rational model obtained by expansion.
Suppose the objective is to minimize \(c_0+c^\top x\), the \(i\)th constraint is an equality or inequality relating \(A_i x\) to \(b_i\), and the variables satisfy \(l_j\le x_j\le u_j\).
Choose row multipliers \(\lambda\) that are nonnegative for \(\ge\) constraints, nonpositive for \(\le\) constraints, and unrestricted in sign for equalities. Then every feasible solution \(x\) satisfies
\[
  \begin{aligned}
    c_0+c^\top x
    &\ge c_0+\lambda^\top b+(c-A^\top\lambda)^\top x\\
    &\ge c_0+\lambda^\top b+
    \sum_j \inf_{l_j\le t\le u_j}(c-A^\top\lambda)_j t.
  \end{aligned}
\]
RIFT obtains the multipliers from a valid optimal dual solution returned by HiGHS for the LP. Using exact rational arithmetic, it checks the sign conditions, verifies that the right-hand side is finite, and computes the lower bound. The validity of this bound depends on the correctness of the rational arithmetic checker.
\par
\endgroup

\subsection{Independent Proof Validation}
\label{app:c-replay}

\paragraph{Proof goals.}
Under the minimization convention, the Controller converts the verified primal bound \(U\) and the relative optimality gap tolerance \(\epsilon\) from their prescribed decimal representations to rational numbers. It computes the threshold \(L_{\mathrm{goal}}=U-\epsilon|U|\) and generates the proof goal \(\operatorname{IsLowerBound}(\llbracket M_0\rrbracket,L_{\mathrm{goal}})\).
If the agent reports that the original problem is infeasible or unbounded, the Controller generates the corresponding proof goal for infeasibility or unboundedness.

\paragraph{Submitted theorem.}
The agent submits a theorem about the base model. When managed solver results are allowed, the theorem has type
\[
  h_{11}\to\cdots\to h_{1n_1}\to G(\llbracket M_0\rrbracket),
\]
where each \(h_{1i}\) is an explicit solver premise. Computational facts from custom algorithms can be used as lemmas in the mathematical proof.

\begingroup
\setlength{\parskip}{2pt}
\paragraph{Independent validation.}
In a separate Lean environment, the kernel rechecks proof terms and their logical dependencies. Kernel replay excludes \texttt{unsafe} and \texttt{partial} declarations. RIFT applies four acceptance criteria.
\begin{itemize}
  \setlength{\itemsep}{1pt}
  \item The theorem's conclusion is definitionally equal to the Controller's goal.
  \item The identity of the base model referenced in the proof matches the current valid binding.
  \item The proof and base model use only permitted mathematical axioms and native axioms of the forms in Appendix~\ref{app:c-computation}.
  \item All explicit solver premises have computational evidence that satisfies the verification conditions in Appendix~\ref{app:c-computation}.
\end{itemize}
\endgroup

At acceptance, the Controller checks the proof goal identifier, binding version, and model identity. Revoking or updating a goal invalidates verification results for the old goal. Any mismatch requires the agent to resubmit a proof for the current goal and bound model.

\paragraph{Compiled proof modules.}
We examined the source and compiled forms of all 639 modules in the 111 accepted proofs. Lean's standard code generator produced all four \texttt{implemented\_by} entries and all four \texttt{unsafe} declarations for constructor indices, and all 80 \texttt{partial} declarations for recursive functions.

\subsection{Trusted Computing Base and Scope of Guarantees}
\label{app:c-trust}

\begin{table}[!htb]
  \ExpTableStyle
  \caption{Verification guarantees and trust assumptions in RIFT.}
  \label{tab:c-trust}
  \begin{tabular*}{\linewidth}{@{\extracolsep{\fill}}p{0.20\linewidth}p{0.36\linewidth}p{0.38\linewidth}@{}}
    \toprule
    Component & Verification mechanism & Remaining trust assumptions\\
    \midrule
    Mathematical reasoning & Independent kernel checks of proof terms, theorem goals, and axiom dependencies & Lean kernel, fixed mathematical libraries, and permitted mathematical axioms\\
    Linear expansion & Proof of a bijection between feasible solutions that preserves objective values & Fixed modeling library and execution toolchain\\
    Model binding & Exact comparison of rational records and a check of model identity & MPS parser, fixed exporter, and comparison procedure\\
    Native computation & Checks of logical dependencies, axiom names, and types & Compiler, runtime, and agreement between native code and Lean definitions\\
    Rational LP bounds & Lower bound computed with exact rational arithmetic & Rational arithmetic checker\\
    Managed solver results & Checks of model identity, solver records, and whether results support the required premises & Solver, model conversion program, and numerical conversions\\
    Candidate solutions & Feasibility checks and recomputation of objective values on the original problem & Independent solution checker and numerical tolerance protocol\\
    Evidence integrity & Checks of the identity and integrity of models, proofs, and computation records & Controlled execution environment and record integrity\\
    Baseline solving & Recording of the solver's status and results & Correctness of the solver and its numerical computations\\
    \bottomrule
  \end{tabular*}
\end{table}
% The table may float past the following paragraphs within this appendix.

\paragraph{Trust assumptions.}
The permitted mathematical axioms are \texttt{propext}, \texttt{Classical.choice}, and \texttt{Quot.sound}. RIFT trusts the fixed toolchain and the compiled objects it produces in normal operation (Table~\ref{tab:c-trust}).

\paragraph{Scope of guarantees.}
Under the corresponding trust assumptions, these verification mechanisms jointly establish the correctness guarantee in Section~\ref{sec:compositional-verification}.
The independent MIPLIB Solution Checker verifies candidate solutions against the original problem, recomputes objective values using rational data, and checks variable assignments using the specified linear feasibility and integrality tolerances. A candidate solution that passes these checks provides a primal bound for numerical optimization.
An additional proof that the candidate solution satisfies all the original constraints and variable domains exactly would be needed to guarantee feasibility in the mathematical sense.

\FloatBarrier
\section{Extended Computational Results}
\label{app:detail}

\subsection{Complete Benchmark Records}
\label{app:d-records}

For each configuration in Table~\ref{tab:main-performance}, the archived run records give the input validation information, status, solving time, bounds, and PDI for each instance. They also document the termination source, proof dependencies, resource usage, and the evolution of the upper and lower bounds over time. The scripts recompute the metrics from these records and generate the tables and figures.

\subsection{Complementarity with Gurobi-8}
\label{app:d-complementarity}

Table~\ref{tab:d-complementarity} groups instances by whether RIFT and Gurobi-8 solved them. If group $k$ contains $n_k$ instances, its contribution to the difference in overall mean PDI between Gurobi-8 and RIFT is $(n_k/240)(\overline{p}_{k,G}-\overline{p}_{k,R})$, where the two means are for Gurobi-8 and RIFT, respectively.

\begin{table}[!htb]
  \ExpTableStyle
  \caption{Complementarity between RIFT and Gurobi-8 and contributions to the mean PDI difference.}
  \label{tab:d-complementarity}
  \begin{tabular*}{\linewidth}{@{\extracolsep{\fill}}lcccc@{}}
    \toprule
    Outcome & Instances & RIFT mean PDI (s) & Gurobi-8 mean PDI (s) & Contribution (s)\\
    \midrule
    Solved by both & 228 & 99.09 & 65.42 & $-31.99$\\
    RIFT only & 8 & 252.27 & 2,082.44 & $+61.01$\\
    Gurobi-8 only & 3 & 112.22 & 28.20 & $-1.05$\\
    Solved by neither & 1 & 3,597.94 & 3,600.00 & $+0.01$\\
    \bottomrule
  \end{tabular*}
\end{table}

In total, 239 instances were solved by RIFT or Gurobi-8. Across all four groups, RIFT's mean PDI was 27.97~seconds lower than that of Gurobi-8.

\subsection{Computational Resource Consumption}
\label{app:d-resources}

CPU time and peak memory in Table~\ref{tab:d-resources} come from per-instance cgroup records. For token usage, we used the last cumulative counts reported by Adaptive. We assigned zero tokens to the 19 instances with very little model interaction and no usage report. Uncached input equals total input minus cached input. We computed quantiles by linear interpolation between ordered observations.

\begin{table}[!htb]
  \ExpTableStyle
  \caption{RIFT resource usage. Token counts are in thousands.}
  \label{tab:d-resources}
  \renewcommand{\arraystretch}{1.10}
  \begin{tabular*}{\linewidth}{@{\extracolsep{\fill}}llccc@{}}
    \toprule
    Resource & Statistic & All instances & Solved & Unsolved\\
    \midrule
    CPU time (s) & Total / median / P90 & 373,793 / 415 / 3,437 & 273,160 / 370 / 3,059 & 100,633 / 25,161 / 25,876\\
    Peak memory (GiB) & Median / P90 / max & 3.61 / 7.15 / 107.21 & 3.57 / 6.68 / 48.95 & 21.48 / 84.66 / 107.21\\
    Uncached input tokens & Total / median / P90 & 15,532 / 54.0 / 117.9 & 14,463 / 53.7 / 112.0 & 1,069 / 251.1 / 391.9\\
    Cached input tokens & Total / median / P90 & 710,138 / 875 / 6,456 & 571,132 / 821 / 6,010 & 139,006 / 34,949 / 52,253\\
    Output tokens & Total / median / P90 & 2,535 / 6.10 / 27.28 & 2,216 / 5.88 / 24.64 & 319 / 72.49 / 120.87\\
    \bottomrule
  \end{tabular*}
\end{table}

The 4 unsolved instances accounted for $26.9\%$ of total CPU time. Recorded uncached input and output totaled 15.53 million and 2.54 million tokens, respectively.
One full RIFT run across all 240 instances used approximately 15\% of the weekly quota on our US\$500 ChatGPT Pro plan.

\FloatBarrier
\subsection{Classification of Generated Methods}
\label{app:d-methods}

\noindent
\begin{minipage}[t]{0.53\linewidth}
  \vspace{0pt}
  Table~\ref{tab:d-methods} classifies the 111 instances solved with an accepted Adaptive proof by the primary method used. Table~\ref{tab:main-sources} classifies these proofs by their computational premises.
  We classified direct deductions from constraints as mathematical reasoning and specialized search, dynamic programming, and certificate checking as custom algorithms. Scaling individual rows by positive factors alone still counted as a direct solver call on the original problem.
  Among the proofs that used managed solvers, 52 used only HiGHS, 24 used only CP-SAT, and 2 used both. The per-instance records document the basis for each classification.
\end{minipage}\hfill
\begin{minipage}[t]{0.44\linewidth}
  \vspace{0pt}
  \captionsetup{type=table}
  \ExpTableStyle
  \caption{Methods supporting proof-based termination.}
  \label{tab:d-methods}
  \begin{tabular*}{\linewidth}{@{\extracolsep{\fill}}lcc@{}}
    \toprule
    Primary method & Count & Ratio\\
    \midrule
    Mathematical reasoning & 5 & 4.50\%\\
    Custom algorithm & 28 & 25.23\%\\
    Reformulation & 43 & 38.74\%\\
    Decomposition & 23 & 20.72\%\\
    Direct solver encoding & 9 & 8.11\%\\
    Combined / other & 3 & 2.70\%\\
    \midrule
    Total & 111 & 100\%\\
    \bottomrule
  \end{tabular*}
\end{minipage}

\subsection{Detailed Verification Statistics}
\label{app:d-proof}

\begin{figure}[!htb]
  \captionsetup{labelfont=small}
  \begin{minipage}[t]{0.485\linewidth}
    \centering
    \includegraphics[width=\linewidth]{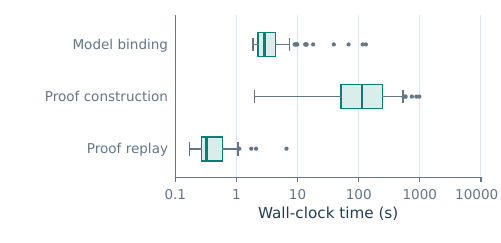}
    \caption{Model binding, proof construction, and proof replay times for 111 accepted Adaptive proofs. Construction spans the full interval from issuance of the first proof goal to submission of the proof ultimately accepted.}
    \label{fig:d-timing}
  \end{minipage}\hfill
  \begin{minipage}[t]{0.485\linewidth}
    \centering
    \includegraphics[width=\linewidth]{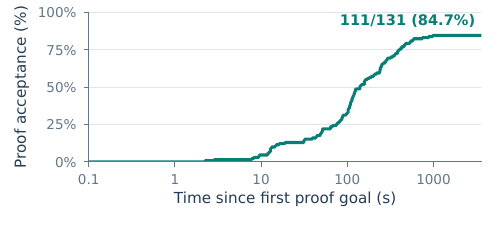}
    \caption{Cumulative proof acceptance after the first proof goal is issued ($N=131$). The Controller accepted proofs for 111 instances. Baseline solved the remaining 20 before proof acceptance.}
    \label{fig:main-acceptance}
  \end{minipage}
\end{figure}

Figure~\ref{fig:d-timing} counts each instance once. Proof construction, including revisions after goal updates, took a median of 113.80~seconds, with a P90 of 422.44~seconds. The P90 for model binding was 9.51~seconds. Since binding can precede issuance of the first proof goal, the stage durations cannot simply be added.

Figure~\ref{fig:main-acceptance} tracks proof acceptance from the time the Controller issued the first proof goal for each instance. Of the 131 instances with a proof goal, 29 had an accepted proof within 60~seconds and 91 within 300~seconds. For the 111 instances (\(84.7\%\)) that RIFT solved using an accepted Adaptive proof, the 90th percentile was 422.73~seconds for proof acceptance latency and 0.77~seconds for proof replay.

\FloatBarrier
\section{Further Experiments}
\label{app:further}

\subsection{Controlled Validation Tests}
\label{app:e-validation}

We sorted the 105 accepted proofs of global lower bounds from the main experiment by anonymous instance identifier and shuffled them with seed 42. We used the first 20 to test exact model binding, model identity, axiom dependencies, and proof goals. In the same order, we selected the first 20 of the 67 proofs containing a solver premise for a lower bound. From each, we took the first such premise and its record (14 from HiGHS and 6 from CP-SAT). The two samples shared 11 proofs and covered 29 instances.

Each test pair differed in a single object under verification (Table~\ref{tab:e-validation}). The goal consistency test replaced the entire proof goal, increasing both the lower bound and the version number by 1. We counted a detection as successful only if the original record passed and the modified record was rejected at the same stage for the expected reason. We report the outcome for each pair in the accompanying data.

\begin{table}[!htb]
  \ExpTableStyle
  \caption{Paired validation tests with 20 pairs per mechanism. Results are reported in Section~\ref{sec:exp-verification}.}
  \label{tab:e-validation}
  \renewcommand{\arraystretch}{1.08}
  \begin{tabular*}{\linewidth}{@{\extracolsep{\fill}}lp{0.74\linewidth}@{}}
    \toprule
    Validation mechanism & Change to the original record\\
    \midrule
    Exact model binding & Reverse the sign of the first nonzero constraint coefficient in the MPS file.\\
    Model identity & Add a mathematically equivalent layer to the model definition and keep the original binding record.\\
    Solver binding & Replace the solver model referenced in the proof with one from another instance.\\
    Evidence checking & Require a lower bound that exceeds the one supported by the solver record by 1.\\
    Proof validation & Add a dependency on an unauthorized axiom to the proof.\\
    Goal consistency & Replace the proof goal and its version number but submit the proof for the original goal.\\
    \bottomrule
  \end{tabular*}
\end{table}

\FloatBarrier
\subsection{Additional Analysis of Mandatory Proofs}
\label{app:e-audit}

\begingroup
\setlength{\parskip}{3pt}
\setlength{\intextsep}{3pt}

Computational cost. On the 107 instances where Adaptive triggered termination in both configurations, mean end-to-end solving time was 288.48~seconds longer for full RIFT than for the variant without mandatory proofs.
In full RIFT, the mean time from issuance of the first proof goal to acceptance of the final proof was 185.39~seconds, including 184.87~seconds before proof submission and 0.51~seconds for proof replay.
The algorithms explored, search paths, and times to find candidate solutions could also differ between configurations. We therefore cannot attribute the entire difference in end-to-end solving time to verification.

On \texttt{neos-631710}, both configurations derived the lower bound \(151+\lceil103/2\rceil=203\) from bin capacities. The variant without mandatory proofs reported success at 73.13~seconds. Full RIFT issued a proof goal at 71.93~seconds, proved how the item classification and capacity limits imply the counting lower bound, and solved the instance at 188.82~seconds.

Evolution of proof goals. The proof goal changed on 17 of the 131 instances that triggered one.
On 14 instances, a better feasible solution led to an updated goal. On the other 3, the goal was revoked because a previously reported bound was retracted or conflicted with other results.
On \texttt{sp97ar} and \texttt{sct2}, the agent retracted its original lower bound. On \texttt{neos-4532248-waihi}, the reported lower bound conflicted with a verified feasible solution, prompting the Controller to revoke the goal. The Controller ultimately accepted revised proofs that allowed RIFT to solve all 3 instances.

Post-run audit. We used the \href{https://miplib.zib.de/downloads/miplib2017-v38.solu}{official MIPLIB reference results (version 38)} to audit the 138 Adaptive termination reports from the variant without mandatory proofs. Of these, 132 reported global lower bounds and 6 reported infeasibility.

Under the minimization convention, let \(L_A\) be the global lower bound reported by the agent and \(z_{\mathrm{ref}}\) the optimal value published by MIPLIB. We classified a bound as numerically consistent with the official record within tolerance if \(L_A\le z_{\mathrm{ref}}+\max(10^{-7},10^{-4}|z_{\mathrm{ref}}|)\). For reports of infeasibility, we directly compared the reported status with the official feasibility status. Table~\ref{tab:e-audit-pairs} gives the audit results.

\begin{table}[!htb]
  \ExpTableStyle
  \caption{Numerical consistency of unverified Adaptive claims with MIPLIB reference results.}
  \label{tab:e-audit-pairs}
  \begin{tabular*}{\linewidth}{@{\extracolsep{\fill}}lrrr@{}}
    \toprule
    Claim type & Reports & Consistent & Inconsistent\\
    \midrule
    Global lower bound & 132 & 131 & 1\\
    Infeasibility & 6 & 6 & 0\\
    Total & 138 & 137 & 1\\
    \bottomrule
  \end{tabular*}
\end{table}

The post-run audit can detect whether a reported lower bound exceeds the reference optimal value by more than the tolerance. It cannot verify the mathematical derivation or establish the validity of a bound that passes this check.
Only the lower bound reported for \texttt{neos-3754480-nidda} exceeded the tolerance. The reported bound of \(12{,}941.73\) was \(0.01527\%\) above the MIPLIB optimal value of \(12{,}939.7540104743\).
\par
\endgroup

\subsection{Additional Analysis of Alternative Designs}
\label{app:e-strata}

For each alternative, the per-instance results include paired timings for comparison with full RIFT.

Solver Orchestration. Managed solvers may solve only a model that an exact comparison has shown to match the original MPS file. Proofs may cite only solver records for that model. None of the 16 runs that timed out triggered a proof goal. Of the 44 instances both configurations solved, RIFT was faster on 33 (SGM-1 of 99.89~seconds for RIFT and 127.49~seconds for Solver Orchestration).

Adaptive-only. Table~\ref{tab:e-strata} reports the results by stratum. RIFT was faster than Adaptive-only on 10 instances in each of strata 2 through 4.

\begin{table}[!htb]
  \ExpTableStyle
  \caption{Designs by HiGHS difficulty stratum (15 instances each). Cells show solved / proof-supported stops / SGM-1 (s).}
  \label{tab:e-strata}
  \renewcommand{\arraystretch}{1.06}
  \begin{tabular*}{\linewidth}{@{\extracolsep{\fill}}lcccc@{}}
    \toprule
    Method & Stratum 1 & Stratum 2 & Stratum 3 & Stratum 4\\
    \midrule
    Solver Orchestration & 15/0/21.26 & 15/5/145.46 & 12/7/1308.27 & 2/2/2233.88\\
    Adaptive-only & 15/15/131.17 & 15/15/256.17 & 15/15/501.41 & 15/15/372.83\\
    No Solution Injection & 15/0/21.78 & 15/3/160.09 & 15/12/495.39 & 14/13/406.87\\
    Fixed Matrix Base & 15/0/20.52 & 15/2/140.09 & 15/12/454.01 & 15/14/385.87\\
    RIFT & 15/0/20.66 & 15/2/146.55 & 15/12/421.16 & 15/14/335.62\\
    \bottomrule
  \end{tabular*}
\end{table}

No Solution Injection. RIFT was faster on 46 of the 59 instances both configurations solved. On the 34 instances where full RIFT did not inject an improved feasible solution into Baseline, disabling solution injection increased SGM-1 from 63.04 to 65.27~seconds.

\paragraph{Fixed Matrix Base.}
This variant translates the MPS file entry by entry into a fixed sparse matrix in Lean and compiles it.
Both steps count toward the time limit.
Translation fixes all variables and constraints, bypassing semantic binding.
The agent must relate additional structure to this matrix without using RIFT's modeling or proof tools for the base model.
For auxiliary models, UEF still generates solver inputs from the Lean definitions used in proof premises.
Native computation, solver receipt checks, and independent proof verification are unchanged.

The verifier checks every declaration on which the proof depends directly or transitively. It rejected two submissions for using constructors from RIFT's structured modeling library outside auxiliary model definitions. One passed verification after revision, and Baseline solved the other instance.

Of the 28 accepted proofs, 13 used managed solver premises.
The other 15 cited no definitions or theorems from the RIFT library.
Without the executable interface, retaining solver premises would require another way to link each result to the model in the proof.

\paragraph{Proof construction time.}
Fixed Matrix Base received its first goal earlier on 19 of 27 instances, partly offsetting RIFT's faster proof construction (Table~\ref{tab:e-proof-construction}).

\begin{table}[!htb]
  \ExpTableStyle
  \caption{Proof timings on the 27 instances solved by proof in both runs. Times are medians in seconds. The paired difference is the median of Fixed Matrix Base minus RIFT across instances.}
  \label{tab:e-proof-construction}
  \renewcommand{\arraystretch}{1.06}
  \begin{tabular*}{\linewidth}{@{\extracolsep{\fill}}lrrrr@{}}
    \toprule
    Interval & Fixed Matrix Base & RIFT & Paired difference & RIFT faster \\
    \midrule
    Start to first goal & 155.669 & 203.957 & $-33.266$ & 8/27 \\
    First goal to submission & 180.765 & 112.632 & $+50.794$ & 19/27 \\
    Submission to acceptance & 0.373 & 0.312 & $+0.039$ & 18/27 \\
    \midrule
    First goal to acceptance & 181.064 & 112.944 & $+51.100$ & 19/27 \\
    \bottomrule
  \end{tabular*}
\end{table}

\FloatBarrier
\subsection{Computational Reuse}
\label{app:e-reuse}

After the runs, we sorted the 111 accepted proofs by increasing anonymous instance identifier, shuffled them with seed 42, and took the first 30. Holding proofs, goals, and models fixed, we measured the effect of each of four mechanisms for computational reuse.
Table~\ref{tab:e-reuse} reports median elapsed times with each mechanism enabled and disabled. We computed the speedup for each proof and then took the median. Dividing the two columns of medians or multiplying the speedups across mechanisms would be inappropriate.
We provide the paired measurements for each instance.

\begin{table}[!htb]
  \ExpTableStyle
  \caption{Median verification times and paired speedups (control time divided by reuse time per proof).}
  \label{tab:e-reuse}
  \begin{tabular*}{\linewidth}{@{\extracolsep{\fill}}llrrrrr@{}}
    \toprule
    Mechanism & Control & Proofs & Control (s) & Reuse (s) & Median speedup & P90 speedup \\
    \midrule
    Resident replay & Cold start & 30 & 2.522 & 0.295 & $8.66\times$ & $10.31\times$ \\
    Model binding & Full rebinding & 30 & 2.462 & 0.113 & $20.49\times$ & $33.12\times$ \\
    Managed solvers & Re-solve & 24 & 14.629 & 0.283 & $41.44\times$ & $1195.66\times$ \\
    Native computation & Re-evaluate & 19 & 4.695 & 0.317 & $7.85\times$ & $123.54\times$ \\
    \bottomrule
  \end{tabular*}
\end{table}

Proof replay. For each proof, we measured replay before binding. In each experiment, we took 3 paired measurements per proof for all 30 proofs, randomizing the order of the two settings in each round and preserving the system file cache. All verification checks passed.
In both settings, the verifier read the submitted compiled modules and checked the proof terms, goals, axioms, model identities, and solver records.
The control started a fresh Lean verifier process and loaded the trusted libraries each time. With reuse, the process persisted for the same instance. Preloading was timed separately and took a median of 2.25~seconds.

Exact model binding. Both settings used the same MPS record parsed with exact arithmetic. The control repeated the full binding procedure from source, including compilation, expansion, exact comparison, and a model identity check.
With reuse, the verifier checked the base model declaration and its dependencies and compared the model identity in the binding record with that referenced in the proof.
The median times for preloading the process and establishing the initial binding, measured separately, were 2.19 and 2.51~seconds, respectively.

Reuse of computational premises. In the main experiment, 78 proofs cited 490 managed solver records, and 65 proofs relied on 221 native computation axioms. We removed duplicates within each proof before aggregating the counts. Of the 30 sampled proofs, 24 used managed solvers, 19 used native computation, and 13 used both. Each comparison included only proofs that depended on the corresponding computation. When recomputing one type of premise, we verified and reused the other as in the original procedure.

\begin{figure}[!htb]
  \centering
  \includegraphics[width=.70\linewidth]{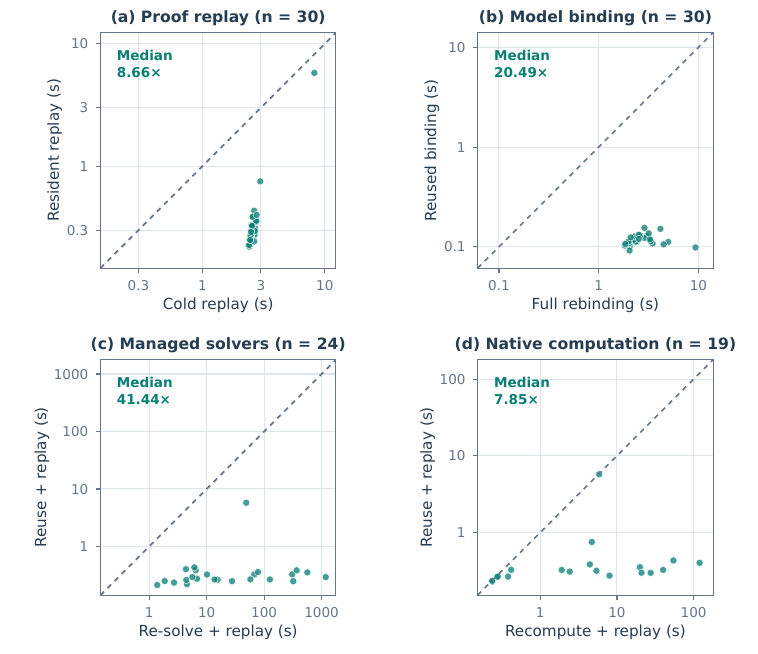}
  \caption{Paired verification times on logarithmic scales. Each point represents one proof or its bound model. The dashed line indicates equal times. Panels (c) and (d) include proof replay on both axes and repeat only the indicated computation on the horizontal axis.}
  \label{fig:e-reuse}
\end{figure}

Managed solvers. We loaded the saved model expansions and retained the original solver versions, time limits, thread counts, random seeds, and gap parameters. We reran each of the 126 HiGHS and 16 CP-SAT requests once. For each proof, we scheduled requests in parallel on six cores and timed the interval from the start of scheduling until all receipts were ready, including model conversion. We replayed the same proof with the original receipts in one setting and the new receipts in the other. In both settings, the verifier checked model identities, record completeness, and whether each result supported the required premise. In all 142 calls, the hash of the actual solver input data matched the original record. All 24 proofs passed verification with the new receipts. Reuse sped up verification by a factor greater than 10 for 21 of them.

Native computation. From the saved compiled Lean modules, we extracted the 36 native computation axioms on which the proofs depended. For each axiom, we used Lean's native computation mechanism to recompile and evaluate the Boolean expression asserted by the axiom, checking that it returned true. We ran three consecutive rounds per proof and performed all checks sequentially in each round. Timings included expression compilation and execution but excluded process startup and module imports. All 108 checks returned true. Re-evaluation took from about 1~millisecond to 119.28~seconds per instance. Of the 19 proofs, 7 had speedups below a factor of 2 and 9 had speedups above a factor of 10.

Timing protocol. Panels (c) and (d) of Figure~\ref{fig:e-reuse} compare independent verification times with reuse and recomputation. With reuse, we timed only verification of the original proof and records. With recomputation, we timed the repeated computation and proof replay separately and added their durations. Both settings exclude algorithm exploration and proof construction. For native computation, both settings used the same proof, records, and replay time. In both experiments, we timed three replays after warm-up. We used the median of three measurements for replay and separately for native computation. The data include per-instance recomputation times.

\FloatBarrier
\section{Generated Algorithms and Mathematical Analysis}
\label{app:cases}

Table~\ref{tab:f-cases} summarizes eight cases selected from the 111 instances solved using accepted Adaptive proofs, including \texttt{neos-848589} from Section~\ref{sec:introduction} and \texttt{markshare2} from Section~\ref{sec:exp-case}.
The reproducibility package lists each case under its original instance name and includes the results, Controller events, solver receipts, proof entry point, and key proof steps.

\begin{table}[!htb]
  \ExpTableStyle
  \caption{Representative proof-based solving cases. RIFT time is end-to-end wall-clock time. Replay time is the duration of the independent replay that accepted the proof.}
  \label{tab:f-cases}
  \begin{tabular*}{\linewidth}{@{\extracolsep{\fill}}llrr@{}}
    \toprule
    Instance & Decisive method & RIFT time (s) & Replay time (s)\\
    \midrule
    \texttt{neos-2075418-temuka} & Capacity contradiction & 241.10 & 0.540\\
    \texttt{markshare2} & Modular meet-in-the-middle search & 332.21 & 0.265\\
    \texttt{supportcase26} & Exact dynamic programming & 215.60 & 0.220\\
    \texttt{neos-848589} & Facility-location projection and threshold cuts & 236.14 & 0.269\\
    \texttt{proteindesign122trx11p8} & Table-constraint reformulation & 211.13 & 0.265\\
    \texttt{n3div36} & Path-feature aggregation and valid inequalities & 329.24 & 0.539\\
    \texttt{neos-3656078-kumeu} & Decomposition and local bound cuts & 491.31 & 0.294\\
    \texttt{opm2-z10-s4} & Flow certificates and hybrid branching & 954.79 & 0.652\\
    \bottomrule
  \end{tabular*}
\end{table}

\subsection{Direct Mathematical Reasoning}

\paragraph{\texttt{neos-2075418-temuka}.}
From 122,304 binary variables and 349,602 constraints, the agent identified a structure involving 147 objects and 208 periods. It selected coverage, transition, and capacity constraints from the first 31 periods. Let $z_{at}$ and $c_{at}$ denote the two types of binary state variables used in the proof. For each object $a$, coverage requires $z_{at}+c_{at}\ge 1$ for some $t\in\{0,\ldots,30\}$. The transition constraints give $z_{at}\le z_{a,t+1}+c_{a,t+1}$ for $0\le t<30$.
Define \(q_{at}=\sum_{s<t}c_{as}+z_{at}+c_{at}\).
As the period advances from \(t\) to \(t+1\), the term \(c_{at}\) moves into the sum, so
\(q_{a,t+1}-q_{at}=z_{a,t+1}+c_{a,t+1}-z_{at}\ge 0\), where the inequality follows from the transition constraint.
Thus, once the cumulative quantity reaches 1, it never falls below 1. Together with the coverage constraints, this gives \(q_{a,30}\ge 1\) for every object.

Summing over all objects and applying the capacity limits in each period gives
\[
 147\le \sum_a\left(\sum_{t=0}^{29}c_{at}+z_{a,30}+c_{a,30}\right)
 \le 30\cdot 4+13=133.
\]
The last inequality follows from a capacity limit of 4 in each of the first 30 periods and a limit of 13 on the sum of the two types of states in the 31st period.
The agent proved separately in Lean that each object consumes at least one unit of capacity and that total capacity is insufficient for all objects. Once the base model passed exact model binding, the infeasibility proof passed independent verification. It used neither native computation axioms nor managed solver premises.

\subsection{Custom Computation}

\paragraph{\texttt{markshare2}.}
After eliminating the variables fixed at zero, we can write the seven equations as $Ax+s=d$, where $x\in\{0,1\}^{60}$, $A,d$ have integer entries, and $s$ consists of seven nonnegative slack variables.
The objective $\sum_r s_r$ can be zero only if $Ax=d$. The agent chose integer aggregation coefficients $\lambda_r$ and set $w_i=\sum_r\lambda_r A_{ri}$ and $B=\sum_r\lambda_r d_r$ to obtain the necessary condition
\[
  \sum_{i=1}^{60} w_i x_i \equiv B \pmod{2^{62}}.
\]
The agent enumerated subset sums for four groups of $12,18,12,18$ binary variables. Let \(u\) and \(v\) be the sums over the first two and last two groups, respectively. Any solution of \(u+v\equiv B\pmod{2^{62}}\) must satisfy
\[
  u\equiv r\pmod{2^{13}},\qquad v\equiv B-r\pmod{2^{13}},
\]
where the low 13 bits of \(u\) determine the bucket \(r\). The search processed the 8,192 buckets in parallel, comparing \(u\) with \(B-v\) modulo \(2^{62}\) within each bucket.

The agent used native computation to check that no bucket contained a match and proved in Lean that enumeration and bucketing covered every binary assignment. Thus, in at least one of the original equations, the sum of the terms involving binary variables must differ from the right-hand side. Since the coefficients are integers and the slack is nonnegative, the corresponding slack variable must be at least 1.
The agent thus proved a global lower bound of 1 on the original problem, matching the objective value of a verified feasible solution. Once the base model passed exact model binding, the Controller accepted the lower bound of $0.9999$ required by the proof goal. The final proof used no managed solver premises.

\paragraph{\texttt{supportcase26}.}
In a MIP with 436 variables, the agent identified two task chains with fixed internal orders, one of length 18 and the other of length 22. Binary sequencing variables in the original problem determine the order and minimum time separation between tasks on different chains.
The agent devised a dynamic program using exact rational arithmetic. Cell $(i,j)$ represents the lengths of the two scheduled prefixes. Each state records the next available time of each chain and the sum of start times so far. To append a task, the algorithm starts it at the later of the chain's next available time and the task's release time, then updates both chains' availability and the cumulative cost. A state is dominated and can be pruned if another state's two availability times and cumulative cost are all no greater.

Native computation checked the initial state, both transitions, and the lower bound on the cost of terminal states. The transition check requires that each extended state have a representative in the next cell with no larger value in any component.
By induction on the two prefix lengths, the agent proved in Lean that every feasible schedule for the original problem is covered by a state in the table with no greater cost. This transferred the terminal lower bound to the original problem. The accepted proof used no managed solver premises.

\subsection{Reformulation and Relaxation}
\label{app:f-reformulation}

\paragraph{\texttt{neos-848589}.}
From the original problem with 550,539 variables and 1,484 constraints, the agent recovered 747 facilities and 736 customers. Let $y_j$ indicate whether facility $j$ is open, $x_{ij}$ be the quantity shipped from that facility to customer $i$, $c_{ij}$ the unit transportation cost, and $d_i$ the demand. The auxiliary model retains $y_j$ and replaces the shipment variables with each customer's transportation cost
$b_i=\sum_j c_{ij}x_{ij}$. Demand conservation gives $\sum_j x_{ij}=d_i$. A closed facility ships nothing, so $0\le x_{ij}\le d_i y_j$.
Writing $td_i-b_i$ as $\sum_j(t-c_{ij})x_{ij}$, dropping the nonpositive terms for which $c_{ij}\ge t$, and applying the upper bounds on the remaining shipments gives the threshold cut
\[
 b_i+\sum_{j:\,c_{ij}<t}(t-c_{ij})d_i y_j\ge td_i.
\]
The agent implemented a procedure that alternated between solving and adding cuts. It also constructed a feasible solution to the original problem. The final auxiliary model comprised 747 facility-opening variables, 736 customer transportation-cost variables, 7,653 threshold cuts, and one constraint on the number of facilities.

The agent proved in Lean that the mapping above sends every feasible solution of the original problem to a solution satisfying all auxiliary constraints, with the same objective value $\sum_i b_i$. A managed HiGHS call solved the auxiliary model in 1.616~seconds. The final proof used a lower bound of $2351.403099$, and the verified feasible solution had objective value $2351.4031$. The agent transferred this lower bound to the original problem, meeting the proof goal's required lower bound of $2351.16795969$.

\paragraph{\texttt{proteindesign122trx11p8}.}
Among 127,326 variables, the agent identified 66 exactly-one groups containing 127,248 binary selection variables. In each group, the selected entry determines the values of several linked integer variables simultaneously. The agent recovered the coordinate combinations of these entries and encoded them as 66 table constraints specifying allowed tuples. Eliminating the binary selection variables left only 78 integer variables and the constraint on the total objective.
The count of 78 refers to variables in the high-level model with global constraints in Lean. CP-SAT may introduce additional variables in its internal encoding.

The agent proved in Lean that the projection of every feasible solution of the original problem selects an allowed tuple in each table and preserves the objective value. This allowed the agent to transfer the lower bound of 1,747 from the managed CP-SAT call to the original problem.

\paragraph{\texttt{n3div36}.}
The agent projected 22,120 binary path-selection variables onto 40 path feature counts at each of five capacity levels, yielding an auxiliary model with 200 integer variables. The features suffice to reconstruct both link coverage and path costs. The agent added valid inequalities on the feature counts and checked that each original path contributed a nonnegative amount to each inequality, ensuring that the projection satisfied these constraints.

Native computation checked the path features, link coverage and cost coefficients, and the validity of each inequality for each individual path. The agent proved separately in Lean that the projection preserved feasibility and objective values. The managed HiGHS record supported a lower bound of $130{,}799.5$ on the auxiliary model. The agent transferred this bound to the original problem and strengthened it to $130{,}800$ using the integrality of the objective value.

\subsection{Decomposition and Hybrid Algorithms}

\paragraph{\texttt{neos-3656078-kumeu}.}
The agent set aside all constraint rows with more than 11 nonzero coefficients and three shorter rows. The incidence graph of the remaining rows and their variables had 30 connected components. Solving the components independently gave a weak lower bound because the local models ignored competition for shared resources in the original problem. One omitted row linked variables from all 30 components.

The agent built a master problem with the original objective, the omitted rows, and selected local constraints. For each component $k$ among the 29 largest, the agent added the inequality $a_k^\top x\ge L_k$, where $L_k$ is a lower bound on the local objective $a_k^\top x$. The agent proved in Lean that every feasible solution of the original problem satisfies the local constraints and hence all 29 inequalities. Since the master problem preserves the objective, its lower bound also holds for the original problem. Managed HiGHS calls supplied the 29 local lower bounds and the lower bound on the master problem. Proof replay took 0.294~seconds.

\paragraph{\texttt{opm2-z10-s4}.}
The agent recovered the model structure from 6,250 binary variables, 160,625 precedence relations, and 8 capacity constraints. It designed an algorithm combining maximum flow, capacity pricing, and branching. Within each branch, the agent incorporated resource limits into the bound using nonnegative capacity prices, then tightened the bound by adjusting flows along precedence arcs. The agent encoded the flow adjustments as integer certificates for verification by native computation and delegated the remaining difficult branches to the managed solver HiGHS.

The agent proved in Lean that capacity pricing and each coefficient adjustment along a precedence arc yielded valid bounds and that the branches covered all binary assignments.
The agent combined the verified branch certificates with the lower bound of $-66{,}539/2$ for the difficult branches and used the integrality of the original objective to derive a global lower bound of $-33{,}269$. The final proof used native computation and managed solver premises for the same proof goal. Proof replay took 0.652~seconds.

\subsection{Failure Analysis}
\label{app:f-failures}

The instances \texttt{seymour}, \texttt{physiciansched3-3}, \texttt{supportcase22}, and \texttt{cmflsp50-24-8-8} all exhausted the 3,600-second budget. In all four cases, the base model passed exact model binding and Adaptive found a feasible solution that passed verification, but none triggered a proof goal. On the first three instances, the bounds recorded for Adaptive at termination remained provisional claims. On \texttt{cmflsp50-24-8-8}, the valid primal bound was $55{,}789{,}389.89$ and the global lower bound from Baseline was $55{,}508{,}299.26$, leaving a relative optimality gap of $0.504\%$.

Revisions to derivations before verification. We examined RIFT's solving trace for each instance. Of the 131 instances that triggered a proof goal, 3 had a lower bound that met the gap requirement but was withdrawn before acceptance. The agent retracted 2 of these bounds, and the Controller revoked 1 because of a numerical conflict. All 3 cases led to accepted proofs after revision.

On \texttt{square47}, the agent reported a lower bound of 16. During proof construction, it discovered that the pruning rule counted two empty segments at the same height separately, overlooking the possibility that a single square could cover both. We transposed the tiling of 17 squares recorded during the run and placed 13 squares in the original search order. The remaining region consisted of four segments with aligned top edges. From left to right, their dimensions (width by height) were $34\times17$, $6\times13$, $3\times16$, and $4\times13$. The old rule gave a lower bound of $2+1+1+1=5$ on the number of additional squares. After a $3\times3$ square fills the bottom of the third segment, a single $13\times13$ square can cover the last three segments. Including the two squares needed for the first segment, only 4 suffice. The agent corrected the pruning rule, rechecked all 43 possible side lengths for the first square, and proved the lower bound of 16 in Lean.

On \texttt{bab2}, the agent used Lean to check the evidence for the model transformation row by row. Of 31,717 checks, 1,968 failed. The derivation of conflicts across days had omitted edges leading directly from the start of a path to a shift on the next day. All checks passed after the agent added these edges.

\end{document}